\documentclass[10pt,a4paper]{article}
\usepackage[a4paper,textwidth=6.25in,textheight=9.40in,centering]{geometry}
\usepackage[OT1]{fontenc}

\usepackage{amsmath,amssymb,amsthm}
\usepackage[hidelinks,pdfauthor={JIA WU},pdftitle={Short-Interval Norms of Centered Hardy-Littlewood Maximal Operators and Gaussian Stripe Extremizers}]{hyperref}
\usepackage[numbers,sort&compress]{natbib}
\DeclareMathSizes{6}{6}{5}{5}
\DeclareMathSizes{7}{7}{5}{5}
\DeclareMathSizes{8}{8}{7}{5}
\DeclareMathSizes{9}{9}{7}{5}
\DeclareMathSizes{10}{10}{7}{5}
\allowdisplaybreaks[2]
\numberwithin{equation}{section}
\newtheorem{theorem}{Theorem}[section]
\newtheorem{lemma}[theorem]{Lemma}
\newtheorem{corollary}[theorem]{Corollary}
\theoremstyle{remark}

\newtheorem{example}[theorem]{Example}
\newcommand{\R}{\mathbb R}
\newcommand{\Z}{\mathbb Z}
\newcommand{\T}{\mathbb T}
\makeatletter
\newcommand{\avgmark}[2]{\setbox0=\hbox{$#1\int$}%
  \vcenter{\hbox to \wd0{\rlap{\hbox to \wd0{\hss$#1#2$\hss}}\box0}}%
}
\newcommand{\av}{\mathop{\mathpalette\avgmark{\relbar}}\nolimits}
\makeatother
\newcommand{\norm}[1]{\left\lVert #1\right\rVert}

\newcommand{\ip}[2]{\left\langle #1,#2\right\rangle}
\newcommand{\dd}{\,d}

\newcommand{\V}{\mathcal V}
\newcommand{\E}{\mathcal E}
\newcommand{\Dy}{\mathcal D_q}
\newcommand{\doi}[1]{\href{https://doi.org/#1}{\texttt{#1}}}
\newcommand{\TV}{\mathrm{TV}}
\newcommand{\ME}{\mathbb E}
\newcommand{\G}{\mathcal G_\infty}
\newcommand{\sgn}{\operatorname{sgn}}
\newcommand{\gnorm}[1]{\norm{#1}_2}
\newcommand{\loss}{\mathcal L}
\newcommand{\J}{\mathcal J}
\begin{document}
\begin{center}
{\LARGE\bfseries Short-interval norms of centered Hardy--Littlewood\\[4pt]
maximal operators and Gaussian stripe extremizers\par}\vspace{12pt}
{\large Jia Wu\par}\vspace{5pt}
{\small University of Chinese Academy of Sciences, Yuquan Road Campus,\\
19A Yuquan Road, Shijingshan District, Beijing 100049, China\\[2pt]
\href{mailto:wujia19@mails.ucas.ac.cn}{\texttt{wujia19@mails.ucas.ac.cn}}\par}\end{center}

\begin{abstract}
For the centered Hardy--Littlewood maximal operator over balls with
radii in $[1,1+h]$, the ordering of the $L^p$ norms by dimension reverses near
$p=1$. For any fixed $d<N$ and all sufficiently small $h>0$, the norms
in dimensions $d$ and $N$ cross at least once for $1<p<\infty$.
Every crossing satisfies $p-1\asymp h$.
For fixed $1<p<\infty$ the norm in dimension $n$ is
$1+a_nh^2/[8(p-1)]+o(h^2)$ as $h\downarrow0$, with the same coefficient
for the maximum of the two endpoint averages. We prove $a_n-a_{n+1}\asymp n^{-2}$
and use an entropy formula to obtain asymptotics uniform in $1\le p<\infty$.
The Fourier variational problem for $a_n$ leads to a Gaussian sign
energy. A one-dimensional stripe maximizes this energy in every dimension.
A computer-assisted estimate shows that all maximizing sequences have
the same limiting radial spectrum, which determines both the limit of $a_n$
and its first correction of order $1/n$.
\end{abstract}

\begingroup\small
\noindent\textit{Keywords.} Hardy--Littlewood maximal operator, sharp norm asymptotics,
Fourier multipliers, extremizers, dimension dependence.\par
\noindent\textit{2020 Mathematics Subject Classification.} Primary 42B25.
Secondary 42B05, 46E30.\par
\endgroup
\thispagestyle{plain}

\section{Introduction}

Which dimension gives the larger norm for the centered Hardy--Littlewood
maximal operator over Euclidean balls? For fixed $1<p<\infty$ and all
radii, the norm equals $p/(p-1)$ on the line and is strictly larger in
every dimension $N\ge2$ \cite[Corollary~1.3 and Proposition~1.5]{CHMNW}.
We prove that restricting the radii to $[1,1+h]$ reverses this comparison
for each fixed $N$ and sufficiently small $h>0$.

In fact, for any fixed $d<N$, the norm in dimension $d$ exceeds that in
dimension $N$ for small $h$ at fixed $1<p<\infty$. At $p=1$ the inequality
reverses. We locate every crossing in $p$ on the scale $p-1\asymp h$.
The comparison rests on a sharp expansion of the norm about the
single-radius value one. Its quadratic coefficient leads to a second
problem in which a one-dimensional stripe is an exact maximizer among
periodic signs in every dimension.

Let $K=\mathbb B^n$ be the closed Euclidean unit ball. For $f\in L^1_{\rm loc}(\R^n)$ set
\begin{equation}\label{eq:def}
 A_rf(x)=\frac{1}{r^n|K|}\int_{rK}f(x+y)\dd y,
 \qquad
 M_{a,K}^bf(x)=\sup_{a\le r\le b} A_r|f|(x)
 \quad(0<a\le b<\infty).
\end{equation}
Dilation gives $\|M_{a,K}^b\|_{p\to p}=g_{p,K}(b/a)$, where
$g_{p,K}(t)=\|M_{1,K}^t\|_{p\to p}$. We compare the full interval
$[1,1+h]$ with its two endpoints. Write
$P_{h,K}f=\max\{A_1|f|,A_{1+h}|f|\}$ and let $T_h$ denote either
$M_{1,K}^{1+h}$ or $P_{h,K}$.

Wu, Wei and Yan \cite[Theorem~1.1]{WWY} proved that
$g_{p,K}$ is continuous in the radius ratio. At the endpoint, Wu, Wei, Yan and Liu
\cite[Theorem~1.1]{WWYL} obtained $g_{1,K}(1+h)=1+n\log(1+h)$.
The elementary bound $1\le g_{p,K}(1+h)\le(1+h)^n$ leaves open
whether a linear term persists for $p>1$. A sharp upper bound must
allow for near extremizers that vary with $h$.

\subsection{The norm expansion and its Fourier representation}
Set \(A=A_1\) and \(B=B_1\), where \(B_r=\partial_r A_r\) in the
strong sense on \(L^s\), \(1\le s<\infty\)
(Lemma~\ref{lem:radius}). We use the same operators on periodic lifts.
Write \(Q_L=[-L/2,L/2)^n\) and \(\T_L^n=\R^n/(L\Z^n)\), with
normalized Haar measure. For real \(\varphi\in L^2(\T_L^n)\) set
\[
 \begin{gathered}
 \E_{Q_L}(\varphi)=\av_{Q_L}\varphi^2-\av_{Q_L}(A\varphi)^2,\\
 \qquad
 \V_{K,L}=\sup_{\substack{\varphi\in C^\infty(\T_L^n;\R)\\
                             \varphi\ \mathrm{nonconstant}}}
 \frac{\av_{Q_L}|B\varphi|}{\sqrt{\E_{Q_L}(\varphi)}},
 \qquad \V_K=\sup_{L>0}\V_{K,L}.
 \end{gathered}
\]
The energy is positive for nonconstant $\varphi$ by
Lemma~\ref{lem:symbol} and Parseval's identity.

Fix $1<p<\infty$, $t>0$ and a smooth nonconstant real $\varphi$ on
$\T_L^n$. For sufficiently small $h$, the test function $w=1+th\varphi$ is
positive and $P_{h,K}w=1+thA\varphi+th^2(B\varphi)_++O(h^3)$.
Since $B\varphi$ has mean zero, a Taylor expansion on the torus gives
\[
 \frac{\|P_{h,K}w\|_p}{\|w\|_p}
 =1+\frac{h^2}{2}
 \left(t\av_{Q_L}|B\varphi|-(p-1)t^2\E_{Q_L}(\varphi)\right)+O(h^3).
\]
The quadratic expression is maximized for
$t=\av_{Q_L}|B\varphi|/[2(p-1)\E_{Q_L}(\varphi)]$ when the numerator
is positive. We cut off these functions on large cubes and then take the supremum
over all test functions and periods. This gives the lower bound in \eqref{eq:main}. The upper bound must account for all
inputs and all intermediate radii.

\begin{theorem}[Quadratic asymptotics]\label{th:main}
For $1<p<\infty$ one has $0<\V_K<\infty$ and
\begin{equation}\label{eq:main}
 \lim_{h\downarrow0}\frac{\norm{T_h}_{p\to p}-1}{h^2}
 =\kappa_{p,K}:=\frac{\V_K^2}{8(p-1)} .
\end{equation}
In dimension $n\ge2$ we have the stronger estimate
\begin{equation}\label{eq:ball}
 \norm{T_h}_{p\to p}
 =1+\frac{\V_K^2}{8(p-1)}h^2+O_{p,K}(h^3).
\end{equation}
\end{theorem}
In particular, retaining only the two endpoints preserves the
leading coefficient. Theorem~\ref{th:quant} quantifies the dependence on $p$. To isolate the role of the ball geometry, define
\begin{equation}\label{eq:gamma}
 m_K(\xi)=\av_K e^{i\xi\cdot y}\dd y,
 \qquad
 \Gamma_K(\xi)=
 \frac{|\xi\cdot\nabla m_K(\xi)|^2}{1-|m_K(\xi)|^2}
 \quad(\xi\ne0),\qquad \Gamma_K(0)=0.
\end{equation}

\begin{theorem}[Fourier variational principle]\label{th:variational}
For every $L>0$,
\begin{equation}\label{eq:var}
 \begin{gathered}
 \V_{K,L}^2=\sup_{\sigma:\T_L^n\to\{-1,1\}}
    \sum_{k\in\Z^n\setminus\{0\}}
    \Gamma_K(2\pi k/L)|\widehat\sigma(k)|^2,\\
 \widehat\sigma(k)=\av_{Q_L}\sigma(x)e^{-2\pi i k\cdot x/L}\dd x .
 \end{gathered}
\end{equation}
The supremum runs over measurable real sign functions. Taking the supremum over \(L>0\) gives \(\V_K^2\).
For \(L\ge 2\) one has
\begin{equation}\label{eq:rate}
 0\le\V_K^2-\V_{K,L}^2\le C_K
 L^{-1}.
\end{equation}
\end{theorem}

Set $a_n=\V_{\mathbb B^n}^2$ and $C_{p,n}(h)=g_{p,\mathbb B^n}(1+h)$.
If we replaced the signs in \eqref{eq:var} by real functions of
unit $L^2$ norm, a single cosine would suffice to approach the
supremum over all periods. Taking its sign, however, introduces every odd harmonic.
The cost of the sign constraint persists in the high-dimensional
limit.

\subsection{Gaussian extremizers and dimension gaps}
For a periodic sign on $\T_L^d$ let
\[
 \nu_\sigma=\sum_{k\in\Z^d}|\widehat\sigma(k)|^2
                 \delta_{|2\pi k/L|^2}.
\]
Parseval's identity makes this a probability measure. Normalizing the coordinate
variance of the ball to one leads to the weights
\begin{equation}\label{eq:gauss-weights}
 \Phi(s)=\frac{s^2}{e^s-1},\qquad
 P_1(s)=\Phi(s)\left(2s-\frac{s^2}{2(1-e^{-s})}\right)
 \qquad(s>0),
\end{equation}
both extended by zero at $0$ and $\infty$. Define
\begin{equation}\label{eq:gaussian-energy}
 \mathcal G_d=\sup_{L>0,\,\sigma:\T_L^d\to\{-1,1\}}\int\Phi\,d\nu_\sigma,
 \qquad \G=\sup_{d\ge1}\mathcal G_d .
\end{equation}
In Theorems~\ref{th:gaussian} and~\ref{th:correction}, $j$ ranges over the positive odd integers.

\begin{theorem}[Gaussian extremizers and radial rigidity]\label{th:gaussian}
The equation
\begin{equation}\label{gs:root}
 \sum_j\frac{\Phi(xj^2)}{j^2}
       \left(2-\frac{xj^2}{1-e^{-xj^2}}\right)=0
\end{equation}
has a unique root $x_*$ in $[1.5932782408298,1.5932782408299]$.
For every $d\ge1$,
\begin{equation}\label{eq:stripe-value}
 \mathcal G_d=\G=\frac8{\pi^2}\sum_j\frac{\Phi(x_*j^2)}{j^2}
       \in(0.5249440380,0.5249440381).
\end{equation}
A maximizer is $\sigma(y)=\sgn\cos(\sqrt{x_*}\,y_1)$ with period
$2\pi/\sqrt{x_*}$, where either sign may be assigned at a zero.
If $\int\Phi\,d\nu_{\sigma_i}\to\G$, then
\begin{equation}\label{eq:stripe-limit}
 \nu_{\sigma_i}\ \rightharpoonup\
 \nu_*=\frac8{\pi^2}\sum_j j^{-2}\delta_{x_*j^2}
 \quad\text{on }[0,\infty],
\end{equation}
even when the dimensions and periods vary with $i$.
\end{theorem}

It follows that $\G<\max_{s\ge0}\Phi(s)$, since $\nu_*$ charges
arbitrarily large odd harmonics. The convergence in
\eqref{eq:stripe-limit} concerns only the radial spectrum. For a
radial perturbation of the multiplier, the first variation of the
optimal value depends only on this spectrum.

\begin{theorem}[First dimension correction]\label{th:correction}
The quadratic coefficients of the centered ball operators satisfy
\begin{equation}\label{eq:an-correction}
 a_n=\G+\frac{\mathcal A_*}{n}+o(n^{-1}),\qquad
 \mathcal A_*=\frac8{\pi^2}\sum_j\frac{P_1(x_*j^2)}{j^2}
 \in(0.8356593093,0.8356593095).
\end{equation}
\end{theorem}

We first let $h\downarrow0$ and then let $n\to\infty$. The stripe
gives the lower bound in \eqref{eq:an-correction}. For the upper bound
we evaluate $P_1$ on near maximizers for the ball and use
\eqref{eq:stripe-limit}. The error term $o(1/n)$ can be larger than
the gap between successive coefficients. We therefore compare successive dimensions by
projection onto a random hyperplane, independently of Gaussian rigidity.

\begin{theorem}[Dimension gaps]\label{th:geometry}
The coefficients satisfy
\begin{equation}\label{eq:disk-gap}
 a_1\ge1,\qquad \sup_{n\ge2}a_n\le999/1000,\qquad
 \min_{1\le n\le5}a_n>2/3.
\end{equation}
With $c=1/12500$ and some absolute $C>0$, for every $n\ge1$,
\begin{equation}\label{eq:adj}
 \frac{c}{n^2}\le a_n-a_{n+1}\le\frac{C}{n^2},
 \qquad
 \frac{c}{n}\le a_n-\mathcal G_\infty\le\frac{C}{n}.
\end{equation}
\end{theorem}
The lower bound $a_1\ge1$ comes from signs of period two.
Our argument leaves open whether $a_1=1$.

\subsection{The transition at the endpoint}
The factor $(p-1)^{-1}$ in \eqref{eq:main} suggests that the
quadratic gain becomes comparable to the endpoint gain when
$p-1$ is of order $h$. In this range entropy measures
the loss due to averaging.
For a smooth compactly supported probability
density \(u\) on \(\R^n\), set \(H(u)=\int_{\R^n}u\log u\dd x\)
with \(0\log0=0\). Define
\begin{equation}\label{eq:profile}
 F_K(\lambda)=\sup_u\left\{\tfrac12\norm{Bu}_1
           -\lambda\bigl(H(u)-H(Au)\bigr)\right\},\qquad\lambda\ge0 ,
\end{equation}
where the supremum is over these densities. Since \(\int Bu=0\), the gain \(\int(Bu)_+\) equals
\(\tfrac12\norm{Bu}_1\). The cost \(H(u)-H(Au)\) is nonnegative
by Jensen's inequality.

\begin{theorem}[Uniform norm asymptotics]\label{th:profile}
For either choice of \(T_h\),
\begin{equation}\label{eq:relative}
 \lim_{h\downarrow0}\ \sup_{1\le p<\infty}
 \left|\frac{\norm{T_h}_{p\to p}-1}{hF_K((p-1)/h)}-1\right|=0 .
\end{equation}
The function \(F_K\) is positive, continuous, convex and strictly
decreasing on \([0,\infty)\). Moreover,
\begin{equation}\label{eq:crit-ends}
 F_K(0)=n,\qquad
 \lim_{\lambda\to\infty}\lambda F_K(\lambda)=\V_K^2/8 .
\end{equation}
\end{theorem}

Thus the quadratic asymptotic formula holds whenever $(p-1)/h\to\infty$,
including paths with $p\to\infty$. At the other end of the profile,
$F_K(0)=n$ increases with dimension. These two limits give the
following comparison.
\begin{corollary}[Reversals of order]\label{cor:cross}
For any $d<N$ there are $0<\alpha<\beta$ depending
on the pair such that, for all sufficiently small $h>0$,
\[
 \begin{aligned}
 C_{p,d}(h)&< C_{p,N}(h) && (1\le p\le 1+\alpha h),\\
 C_{p,d}(h)&> C_{p,N}(h) && (1+\beta h\le p<\infty).
 \end{aligned}
\]
There is at least one crossing, and every crossing satisfies
$\alpha h<p-1<\beta h$.
For $d=1$, every $N\ge2$ and fixed $1<p<\infty$, the inequality
$C_{p,1}(h)>C_{p,N}(h)$ for small $h$ reverses for all sufficiently
large $h$, with equality for at least one intermediate $h$.
\end{corollary}

\subsection{Dependence on the set of radii}
The preceding asymptotic formula is the same for
the full interval and its two endpoints. A finer comparison is possible near
$p=1$.
For compact $\mathcal R\subset[1,1+h]$ containing both endpoints set
\[
 T_{\mathcal R}f=\sup_{r\in\mathcal R}A_r|f|,\qquad
 W_{\mathcal R}=\norm{T_{\mathcal R}}_{1\to1}.
\]
The inclusions of the sets of radii give \eqref{eq:relative} for
$T_{\mathcal R}$ by comparison with $P_{h,K}$ and $M_{1,K}^{1+h}$.
\begin{theorem}[Logarithmic endpoint law]\label{th:loglaw}
Fix \(H_0>0\). Uniformly for \(0<h\le H_0\), every such
\(\mathcal R\), and \(0<\delta=p-1\le\min(h,1)\),
\begin{equation}\label{eq:loglaw}
 \log\frac{W_{\mathcal R}}{\norm{T_{\mathcal R}}_{p\to p}}
 =\frac{n\delta}{p}\log\frac h\delta+O_{K,H_0}(\delta).
\end{equation}
In particular, as \(h\downarrow0\) with \(p-1=o(h^2)\),
\begin{equation}\label{eq:gap-intro}
 g_{p,K}(1+h)-\norm{P_{h,K}}_{p\to p}
       =\tfrac12 n^2 h^2+o(h^2).
\end{equation}
\end{theorem}
For fixed $\mathcal R$ and $h$, the norm loss is asymptotic to
$nW_{\mathcal R}\delta\log(1/\delta)$ as $\delta\downarrow0$.
For shrinking windows the common logarithmic term cancels in
\eqref{eq:gap-intro}. See Corollary~\ref{cor:mesh} for general gaps.
The profile satisfies
\begin{equation}\label{eq:small-lambda}
 F_K(\lambda)=n-n\lambda\log(1/\lambda)+O_K(\lambda)
 \qquad(\lambda\downarrow0).
\end{equation}
To see this, take \(\delta=\lambda h\) in \eqref{eq:loglaw}, use
\(W_{\mathcal R}=1+nh+O_n(h^2)\), and pass to the limit at fixed
\(0<\lambda\le1\) by Theorem~\ref{th:finite} below.

\subsection{Relation to earlier work}
Restricting the radii to $0<r<\gamma$ leaves the full strong $L^p$ norm
unchanged for $1<p<\infty$ \cite{WNWY}. For pointwise continuity
of the centered maximal function see \cite[Theorem~1.2]{WangWY}.
The positive lower cutoff in \eqref{eq:def} makes the ratio $b/a$
an essential parameter. Naor and Tao \cite{NT} compare restricted
and full weak $(1,1)$ norms on microdoubling spaces. The Solyanik
estimates of Hagelstein and Parissis \cite{HP} concern a different
limit in which the level approaches one.

On the line, Grafakos and Montgomery--Smith \cite{GM} determined
the uncentered strong norm and Melas \cite{Melas} the centered weak
$(1,1)$ constant. For lower bounds on individual inputs, see
\cite{IZ,Zbarsky}. For Euclidean balls, Stein
\cite[Theorem~13]{Stein1982} obtained dimension-free $L^p$ bounds
and outlined the proof. Stein and Str\"omberg \cite[Theorem~A]{SS}
subsequently gave a detailed proof. Bourgain,
Mirek, Stein and Wr\'obel \cite{BMSW} proved dimension-free variation
estimates for the family of averages.

For the full range of radii, Ciccone and Wr\'obel \cite{CW}
showed that the maximal norms for balls and for the heat semigroup
have a common high-dimensional limit. Ciccone, Hormozi, Madrid,
Niksi\'nski and Wr\'obel \cite[Corollary~1.4]{CHMNW} identified this limit as $p/(p-1)$.
Their strict comparison with dimension one, together with our
short-interval expansion, gives a crossing as the radius ratio varies
at fixed $p$ (Corollary~\ref{cor:cross}).

Stripe patterns arise in other variational problems with competing
interactions. Giuliani, Lebowitz and Lieb \cite{GLL} proved simple
periodicity in a one-dimensional sharp-interface model. Daneri and
Runa \cite{DR} established stripe minimality for energies involving
perimeter and nonlocal interactions. In \eqref{eq:gaussian-energy}
the energy has no perimeter term. The multiplier decays at both ends of
the frequency range, and the main issue is to control how the sign
constraint distributes energy among harmonics.

\subsection{Outline of the proof}
Two estimates give the norm asymptotics. For bounded $(p-1)/h$ we
localize the entropy loss in Section~\ref{sec:prelim}. In the quadratic
regime, the deficit in Young's inequality controls translations of near
extremizers. A convolution correction transfers the periodic Fourier
estimate of Section~\ref{sec:var} to these functions on $\R^n$ in
Section~\ref{sec:quadratic}. Section~\ref{sec:joint} matches the two estimates.

The multiplier expansion in Section~\ref{sec:geometry} enters two separate
arguments. Radial rigidity determines the correction of order $1/n$.
Random hyperplane projection gives the finer estimates on the gaps
needed in Section~\ref{sec:reverse}. The main inputs are summarized below.
\begin{center}
\small
\begin{tabular}{@{}l@{\quad$+$\quad}l@{\quad$\longrightarrow$\quad}l@{}}
Fourier formula (Thm.~\ref{th:variational}) & Radial rigidity (Thm.~\ref{th:gaussian}) & First correction (Thm.~\ref{th:correction})\\
Fourier formula (Thm.~\ref{th:variational}) & Projection and finite bounds & Dimension gaps (Thm.~\ref{th:geometry})\\
Uniform estimate (Thm.~\ref{th:profile}) & Dimension gaps (Thm.~\ref{th:geometry}) & Crossings in $p$ (Cor.~\ref{cor:cross})
\end{tabular}
\end{center}
Appendix~\ref{gs:check} supplies the estimates for Section~\ref{sec:gauss}.
Appendices~\ref{sec:finitegap} and~\ref{sec:explicitgap} give the finite
comparisons and the threshold for projection in Section~\ref{sec:geometry}.

\section{The entropy formula near \texorpdfstring{\(p=1\)}{p=1}}\label{sec:prelim}
Put \(\delta=p-1\). We first consider the case of bounded \(\delta/h\).

Write \(d\mu(y)=|K|^{-1}\mathbf1_K(y)\,dy\), \(\tau_yu(x)=u(x+y)\)
and \(Au=\int\tau_yu\dd\mu(y)\). The same convention applies
to periodic lifts. The reflection of a measure \(\lambda\) through zero
is denoted by \(\check\lambda\). Constants indexed by \(K\) may depend on \(n\).

\subsection{Spherical averages and the radius derivative}
Let $\rho_K(y)=|y|$, let $\nu$ be the uniform probability measure
on $\partial K$ and let $\nu_r$ be its pushforward under $y\mapsto ry$.
For $n=1$ the two endpoints have mass $1/2$ each.
\begin{lemma}\label{lem:radius}
Let $1\le s<\infty$, $f\in L^s(\R^n)$ and $S_rf(x)=\int f(x+ry)\dd\nu(y)$. The map $r\mapsto A_rf$ is continuously differentiable as an $L^s$-valued function on $(0,\infty)$, and
\begin{equation}\label{eq:radius}
 A_rf=\frac{n}{r^n}\int_0^r u^{n-1}S_uf\dd u,
 \qquad B_rf=\frac nr(S_rf-A_rf).
\end{equation}
The convolution measure $\beta_r$ of $B_r$ has mass zero, is supported in $rK$, and satisfies $\norm{\beta_r}_{\mathrm{TV}}\le 2n/r$. For each compact interval $[a,b]\subset(0,\infty)$, there is a full-measure set of $x$ on which
\begin{equation}\label{eq:path}
 A_tf(x)=A_af(x)+\int_a^t B_rf(x)\dd r\qquad (a\le t\le b).
\end{equation}
Here the left side is the volume average in \eqref{eq:def}, and $B_rf$ has a jointly measurable representative.
\end{lemma}

\begin{proof}
Strong continuity of translations and dominated convergence give
continuity of $S_rf$ in $L^s$. Differentiating the
polar integral gives \eqref{eq:radius}, with $\beta_r=(n/r)(\nu_r-\mu_r)$ where
$\mu_r$ is the dilation of $\mu$. The support, mass and
variation bounds follow.

Choosing a finite Borel representative of $f$ gives jointly measurable averages
(set undefined surface integrals to zero). By Fubini's theorem and translation invariance, the
choice of representative is immaterial almost everywhere
in $x$ for fixed $r$, and almost everywhere in $(r,x)$. Minkowski gives
$\|\int_a^b|B_rf|\,dr\|_s\le 2n\log(b/a)\|f\|_s$.
Thus the pointwise integral represents the Bochner integral at each
fixed endpoint. The fundamental theorem of calculus gives \eqref{eq:path} on a
countable dense set simultaneously almost everywhere. At each such point
both sides are continuous in $t$, the left by local integrability and the
fact that spheres have Lebesgue measure zero. This also gives measurability of the supremum.
\end{proof}

For $f\ge0$ and $0<h\le1$ it follows in particular that
\begin{equation}\label{eq:pos-path}
 M_{1,K}^{1+h}f\le Af+\int_1^{1+h}(B_rf)_+\dd r
 \le Af+\int_1^{1+h}|B_rf|\dd r,
\end{equation}
where $u_+=\max(u,0)$. These bounds directly yield a finite $L^p$ norm. The proof of the lemma also applies to bounded continuous periodic functions in the uniform norm, since translations are uniformly continuous on the compact torus.

\subsection{Exact endpoint norms}
\begin{lemma}\label{lem:envelope}
At \(p=1\), for every \(h>0\),
\begin{equation}\label{eq:joint-L1}
 g_{1,K}(1+h)=1+n\log(1+h),
 \qquad
 \norm{P_{h,K}}_{1\to1}=2-(1+h)^{-n}.
\end{equation}
\end{lemma}

\begin{proof}
The pointwise supremum of the averaging kernels over \(1\leq r\leq1+h\)
is
\[
 |K|^{-1}\max(1,\rho_K(y))^{-n}\mathbf1_{(1+h)K}(y).
\]
Radial integration gives \(1+n\log(1+h)\). For the two
endpoints the envelope equals the kernel at radius one on \(K\) and the
kernel at radius \(1+h\) on \((1+h)K\setminus K\). Its integral is
\(2-(1+h)^{-n}\). Convolution with each envelope dominates the corresponding
maximal operator on nonnegative inputs. Thus its integral is an upper
bound for the norm on every \(L^p\), \(1\leq p<\infty\).
For the reverse \(L^1\) bound, test against a nonnegative smooth
approximate identity of integral one. Choose a countable dense subset of \([1,1+h]\) containing both endpoints.
For each radius in this set, the averages converge almost everywhere to
the reflected kernel, which is continuous away from a boundary of measure zero. On the common set of full
measure, the limit inferior of the
maximal output dominates the reflected envelope. Reflection preserves its integral. For the
two-radius maximum, the same argument uses just the two endpoint kernels. Fatou's lemma proves
\eqref{eq:joint-L1}. The first identity was proved
in \cite{WWYL}.
\end{proof}

\subsection{Column estimates for arbitrary sets of radii}\label{subsec:columns}
Throughout this subsection constants may depend on \(K,H_0\), and
\(0<h\le H_0\). Set \(\rho=\rho_K\) and
\[
 w(s)=\max\{r^{-n}:r\in\mathcal R,\ r\ge s\}\qquad(s\ge0),
\]
where the empty maximum is zero. This is a nonincreasing function,
equal to one for \(s\le1\). We have
\begin{equation}\label{eq:env-all}
 W_{\mathcal R}=\frac1{|K|}\int_{\R^n}w(\rho(y))\dd y
                =n\int_0^{1+h}w(s)s^{n-1}\dd s .
\end{equation}
The upper bound follows by convolution. For the lower bound,
repeat the approximate identity
argument of Lemma~\ref{lem:envelope} with a countable dense subset of \(\mathcal R\) containing the
endpoints. It gives the envelope off a null set, since exceptions
can occur only at discontinuities of \(w\) or on the countably many
dilation boundaries.

For a Borel radius choice \(r(x)\in\mathcal R\) use the kernel \(k(x,z)=r(x)^{-n}\mathbf1_{\{\rho(z-x)\le r(x)\}}/|K|\).
Define its column mass and the loss at a point by
\[
 C(z)=\int k(x,z)\dd x,\qquad
 E(x,z)=w(\rho(z-x))-|K|k(x,z)\ge0 .
\]
Thus \(\int E(x,z)\dd x=|K|(W_{\mathcal R}-C(z))\).

\begin{lemma}[Size of almost maximal columns]\label{lem:columns}
For every unit cube \(Q\) and \(s>0\),
\begin{equation}\label{eq:columns}
 |\{z\in Q:W_{\mathcal R}-C(z)\le hs\}|\le C_{K,H_0}s^n .
\end{equation}
\end{lemma}
\begin{proof}
A unit cube has diameter $\sqrt n$, so it meets at most
$(\lceil\sqrt n\rceil+2)^n$ half-open unit cubes of the standard grid.
It therefore suffices to consider axis-parallel half-open cubes.
Choose the standard coordinate vectors $y_i=p_i=v_i$.
Since $\nabla\rho(y_i)=p_i$, for any $\eta>0$ and $y,y'$ in
a sufficiently small neighborhood of $y_i$ we have
\begin{equation}\label{eq:charts}
 |\rho(y)-\rho(y')-p_i\cdot(y-y')|\le\eta|y-y'|.
\end{equation}
Take \(\eta\) so small that \(4\eta<\min_{|d|=1}\max_i|p_i\cdot d|\).
Partition \(Q\) into a fixed number of small cubes. In one such cube
with center \(z_0\), consider
\[
 x_i(t)=z_0-y_i+b-tv_i,\quad b\in v_i^\perp,\qquad
 f_{i,z}(t)=\rho(z-x_i(t)).
\]
Take \(-T\le t\le T\) and \(b\) in a small fixed disk about zero.
First choose \(T>0\) small, then the disk and the cubes sufficiently
small, so that \eqref{eq:charts} holds throughout each chart. In
dimension one the disk is a point with mass one. For constants
\(0<m<M\) independent of the choices, every \(f_{i,z}\) has slopes
between \(m\) and \(M\) in the sense of difference quotients. It crosses
one at a unique \(a_i(z)\in[-T/2,T/2]\), and its range contains
\([1-\gamma,1+\gamma]\) for some fixed \(0<\gamma<1\).

Let \(G\) be the portion of the set in \eqref{eq:columns} in this cube.
By Fubini and Markov's inequality, we can fix one \(b\) in each chart
so that on a common subset \(G'\) of measure at least \(|G|/2\),
\begin{equation}\label{eq:lines}
 \int_{-T}^T E(x_i(t),z)\dd t\le C_0 hs
 \qquad(z\in G',\ 1\le i\le n).
\end{equation}
Indeed, the integral over the disk and \(G\) is at most
\(|K|hs|G|\) for each index. Choose a slice with at most the average
and discard at most \(1/(2n)\) of the mass of \(G\) for each index.
With these lines fixed, the map \(z\mapsto(a_i(z))_{i=1}^n\) is
uniformly bi-Lipschitz. More precisely, for any distinct \(z,z'\)
one can choose an index and interchange the two points so that
\begin{equation}\label{eq:transverse}
 c_0|z-z'|\le f_{i,z'}(t)-f_{i,z}(t)\le C_1|z-z'|
               \qquad(-T\le t\le T).
\end{equation}
This follows from \eqref{eq:charts} by maximizing
\(|p_i\cdot(z'-z)|\). The bounds on the slopes then give the assertion.

Put \(q=\min(h,\gamma/2,mT/4)\), so \(q\asymp_{K,H_0} h\).
For \(s\) bounded below the claim follows from \(|Q|=1\), so we take \(s\) small.
In a fixed chart abbreviate \(a_i(z)\) to \(a\), and put
\[
 J_a=[a+\alpha q,a+2\alpha q],\qquad
 D=\{t:r(x_i(t))\ge1+m\alpha q\}.
\]
Choose \(\alpha>0\) small with \(2M\alpha<1/4\) and \(2\alpha<1\).
On \(J_a\) one has \(1+m\alpha q\le f_{i,z}\le1+2M\alpha q\le1+h\).
On \(J_a\setminus D\) the chosen average misses the point, losing
at least \((1+H_0)^{-n}\). On \(D\cap[-T,a]\) it loses at least
\(1-(1+m\alpha q)^{-n}\gtrsim q\). Thus \eqref{eq:lines} gives
\begin{equation}\label{eq:slice-count}
 |J_a\cap D|\ge\alpha q/2,\qquad |D\cap[-T,a]|\le C_2s .
\end{equation}
The first bound uses \(hs\lesssim qs\) and the smallness of \(s\).

Let \(A_i=\{a_i(z):z\in G'\}\), assumed nonempty. Replacing \(a\)
in the second estimate by \(\sup A_i\) is justified by passage to the limit.
A maximal family of disjoint intervals \(J_a\) with \(a\in A_i\)
has at most \(C(1+s/q)\) members, since those lying to the left
of \(\sup A_i\) occupy disjoint portions of \(D\), and at most
a bounded number can extend to the right. Intervals of radius \(\alpha q\) about the corresponding
values of \(a\) cover \(A_i\), with total length \(O(s+q)\).
Their Cartesian products cover the image of \(G'\). The inverse
Lipschitz bound (or the outer measure estimate for Lipschitz maps) gives
\(|G'|\lesssim(s+q)^n\), sufficient if \(s\ge c_*q\) for any
fixed \(c_*>0\).

Suppose \(s<c_*q\). If \(c_*\) is sufficiently small,
\eqref{eq:slice-count} forces \(\operatorname{diam} A_i\le2\alpha q\)
for every \(i\). Otherwise a whole \(J_a\) lies below \(\sup A_i\),
contradicting the second bound. Hence \(|z-z'|\le C_3\alpha q\)
on \(G'\), with \(C_3\) independent of \(\alpha\). Choose
\(\alpha\) small enough at the outset that \(C_1 C_3\alpha<1/4\),
and then fix \(c_*\).

For two distinct points of \(G'\) use \eqref{eq:transverse}. Write
\(f=f_{i,z}\), \(g=f_{i,z'}\) and \(d=c_0|z-z'|\). Thus
\(d\le g-f\le q/4\). Whenever \(1-d\le f(t)\le1+q/2\),
both arguments are at most \(1+h\). On this range we have
\[
 E(x_i(t),z)+E(x_i(t),z')\ge c\,[w(f(t))-w(f(t)+d)] .
\]
Indeed, if the chosen radius covers both points, the kernel height is at most
\(w(g(t))\). Otherwise the second loss is at least
\((1+H_0)^{-n}\), whereas the bracket is at most one.
Changing variables by \(f\), whose slope is at most \(M\), gives
\begin{align*}
 hs&\gtrsim\int_{1-d}^{1+q/2}[w(v)-w(v+d)]\dd v\\
   &\ge d\,[1-(1+q/2)^{-n}]\gtrsim dh.
\end{align*}
The middle inequality follows by canceling the overlap and retaining the two end integrals of length
\(d\). Thus \(\operatorname{diam}G'\lesssim s\), proving the lemma
after summing over the fixed partition.
\end{proof}

\begin{proof}[Proof of Theorem~\ref{th:loglaw}]
Write \(W=W_{\mathcal R}\). For a nonnegative input supported in a
unit cube \(Q\), apply Minkowski's integral inequality and then
H\"older's inequality to a linearization \(T\) as above. Since
\(k\le |K|^{-1}\), we obtain
\[
 \norm{Tf}_p\le |K|^{-\delta/p}
   \int_Q f(z)C(z)^{1/p}\dd z
 \le |K|^{-\delta/p}\norm f_p
     \left(\int_Q C(z)^{1/\delta}\dd z\right)^{\delta/p}.
\]
By \(1\le W\le(1+H_0)^n\) and Lemma~\ref{lem:columns},
\[
 \int_Q (C(z)/W)^{1/\delta}\dd z
 \le\int_Q \exp\!\left(-\frac{W-C(z)}{\delta W}\right)\dd z
 \lesssim (\delta/h)^n .
\]
Indeed, the layer integral is at most
\(C(\delta W/h)^n\int_0^\infty e^{-t}t^n\dd t\), by applying
\eqref{eq:columns} with \(s=t\delta W/h\). A measurable choice of radius gives the
bound for finite maxima. It extends to \(T_{\mathcal R}\)
by continuity in the radius and monotone convergence. For general
inputs, decompose the function over unit cubes. At each output point at most
\(N_{K,H_0}\) cubes contribute, giving a factor \(N_{K,H_0}^{\delta/p}\)
in the norm. Since \(\log W\) is bounded, we conclude
\[
 \norm{T_{\mathcal R}}_{p\to p}
 \le W^{1/p}(\delta/h)^{n\delta/p}e^{O(\delta)}
 = W(\delta/h)^{n\delta/p}e^{O(\delta)} .
\]

For the reverse bound, let \(u\) be the uniform probability density
on the Euclidean ball of radius \(b=\varepsilon\delta/h\) centered at the origin,
where \(\varepsilon>0\) is a fixed small constant. Let \(D_K\) be a
Lipschitz constant for \(\rho\). At \(x\) choose the smallest radius in \(\mathcal
R\) greater than or equal to
\(\min(1+h,\rho(-x)+D_K b)\). This covers every \(z\) in the ball
with \(\rho(z-x)\le1+h\). The kernel height, multiplied by
\(|K|\), is at least
\(w(\min(1+h,\rho(z-x)+2D_K b))\) for every such \(z\).
Thus \eqref{eq:env-all} and radial integration give
\[
 \int T_{\mathcal R}u\ge W-
 n\int_0^{1+h}\!\!
   [w(t)-w(\min(1+h,t+2D_Kb))]t^{n-1}\dd t
 \ge W-C hb .
\]
To estimate the difference, extend \(w\) past \(1+h\) by its endpoint value.
The unweighted integral of the difference is at most
\(2D_Kb[1-(1+h)^{-n}]\). The output has support of uniformly
bounded volume. By H\"older's inequality, its \(L^p\) norm is at least
\(e^{-C\delta}(W-C hb)\), and
\(\norm u_p=(|\mathbb B^n|b^n)^{-\delta/p}\). Taking
\(\varepsilon\) small proves \eqref{eq:loglaw}.

For $\delta=o(h^2)$ the factor $(\delta/h)^{n\delta/p}$ tends to
one, with value one at $\delta=0$ by continuity. Extract this common factor
before subtracting the norm estimates. The remaining error is
$O_K(\delta)=o(h^2)$, while \eqref{eq:joint-L1} gives the endpoint
difference $n^2 h^2/2+O_K(h^3)$. This proves \eqref{eq:gap-intro}.
\end{proof}

For a compact set of radii, let \(d_i\) be the lengths of the open
intervals complementary to \(\log\mathcal R\) in
\([0,\log(1+h)]\). The collection may be empty. Write
\(G(\mathcal R)=\sum_i d_i^2\). Then
\begin{equation}\label{eq:gaps}
 1+n\log(1+h)-W_{\mathcal R}
 =\sum_i(nd_i-1+e^{-nd_i})
 =\bigl(n^2/2+O_n(h)\bigr)G(\mathcal R).
\end{equation}
The two envelopes agree on the retained radii. In a gap the
selected envelope uses the larger endpoint. Radial integration
gives the first equality and Taylor's formula the second.

\begin{corollary}[A second-order transition]\label{cor:mesh}
Suppose \(h\downarrow0\), \(\delta\log(1/h)/h^2\to\tau<\infty\)
and \(G(\mathcal R)/h^2\to\theta\). Then
\begin{equation}\label{eq:second-window}
 \norm{T_{\mathcal R}}_{p\to p}
 =1+nh-\left(\frac n2+\frac{n^2}2\theta+n\tau\right)h^2+o(h^2).
\end{equation}
Among sets of exactly \(m+1\) radii including the endpoints, the unique
maximizing selection at \(p=1\) is \(r_i=(1+h)^{i/m}\),
\(0\le i\le m\). The minimum loss relative to the full interval
is asymptotic to \(n^2h^2/(2m)\) if \(\delta=o(h^2/m)\), even
for varying \(m\).
\end{corollary}
\begin{proof}
Under the first hypothesis \(\delta=o(h^2)\), and
\(\delta\log(h/\delta)/h^2\to\tau\), since
\((\delta/h^2)\log(h^2/\delta)\to0\). Use \eqref{eq:loglaw}
and \eqref{eq:gaps}, with the usual zero convention.
For a finite selection the \(d_i\) sum to \(\log(1+h)\).
Strict convexity of \(nd-1+e^{-nd}\) gives the exact optimizer
at \(p=1\). For \(\delta=o(h^2/m)\) the difference of the two norms
is the difference in \eqref{eq:gaps} times the common factor
\((\delta/h)^{n\delta/p}=1+o(1)\), up to \(O_K(\delta)\).
Use \(G(\mathcal R)\ge\log^2(1+h)/m\), with equality for equal
logarithmic gaps. The minimum exists because the finite maximum depends continuously
on the radii in operator norm. This follows from \(L^1\) continuity of
the kernels. A repeated radius can be replaced by an additional
distinct radius without decreasing the norm. In the same regime a
sequence of selections has loss asymptotic to the minimum if and
only if
\[
 \sum_{i=1}^m(d_i-\bar d)^2=o(h^2/m),\qquad
 \bar d=\log(1+h)/m,
\]
by the identity \(G(\mathcal R)=m\bar d^2+\sum_i(d_i-\bar d)^2\).
\end{proof}
\subsection{The entropy formula for bounded ratios}\label{subsec:transition}
For a compactly supported probability density \(u\) of finite entropy
write
\[
 D_r(u)=H(u)-H(A_ru),\qquad J_r(u)=\tfrac12\norm{B_ru}_1 .
\]
By Jensen's inequality \(D_r(u)\ge0\), while \(J_r(u)\le n/r\)
by \eqref{eq:radius}. Thus \(F_K(\lambda)\) in \eqref{eq:profile}
is the supremum of \(J_1(u)-\lambda D_1(u)\) over smooth compactly
supported probability densities. The value is unchanged if we allow
compactly supported probability densities
in \(L^s\) for some \(s>1\). Indeed, the mollified densities converge
in \(L^1\) and \(L^s\) on a common bounded support. The entropies converge
by uniform integrability, since \(t\log t=o(t^s)\) at infinity, and the
same argument applies after averaging. The gain converges by the
\(L^1\) bound on \(B_1\).

\begin{theorem}[Finite ratios]\label{th:finite}
For either choice of \(T_h\), along every path with \(h\downarrow0\),
\(p\ge1\) and \((p-1)/h\to\lambda<\infty\),
\begin{equation}\label{eq:crit-limit}
 \frac{\norm{T_h}_{p\to p}-1}{h}\longrightarrow F_K(\lambda).
\end{equation}
Here \(F_K\) is continuous, convex and nonincreasing, with \(F_K(0)=n\).
\end{theorem}

\begin{proof}
As a supremum of affine functions with nonpositive slopes, the profile
is convex and nonincreasing. It is bounded above by \(n\).
To prove nonnegativity, fix
a smooth compactly supported probability density \(u\).
For \(v_a(x)=a^{-n}u(x/a)\), a change of variables gives
\(D_1(v_a)=H(u)-H(A_{1/a}u)\). As \(a\to\infty\), \(A_{1/a}u\to u\)
uniformly on a common compact support, so \(D_1(v_a)\to0\).
At zero, smooth approximate identities give \(F_K(0)=n\), since
the measure \(\beta_1=n(\nu-\mu)\) has total variation \(2n\).
Indeed the measures with densities \(B_1 u_j\) for a smooth approximate
identity \(u_j\) converge weakly to \(\check\beta_1\). Testing against
continuous functions bounded by one gives the lower bound \(2n\)
for the limit inferior of their norms.
The convolution inequality gives the upper bound. Convexity implies continuity in the
interior. At zero, lower semicontinuity
and monotonicity give right continuity.

\emph{Lower bound by fixed tests.}
Write \(\lambda_h=\delta/h\) and assume for now that \(\lambda_h\)
stays bounded. For any fixed smooth test \(u\) in \eqref{eq:profile},
\[
 P_{h,K}u=Au+h(B_1u)_++O_u(h^2)
\]
uniformly on a common compact support. For bounded \(t\ge0\),
\(t^{1+\delta}=t+\delta t\log t+O(\delta^2)\) uniformly as
\(\delta\downarrow0\), including at zero, by the bound on
\(t^{1+\theta}(\log t)^2\) for \(0\le\theta\le1\).
Since \(\int B_1u=0\), it follows that
\[
 \frac{\norm{P_{h,K}u}_p^p}{\norm u_p^p}
 =1+hJ_1(u)-\delta D_1(u)+o_u(h).
\]
Taking the root and optimizing the resulting lower limit over the fixed tests proves
the lower bound in \eqref{eq:crit-limit}.

\emph{Upper bound on a fixed cube.}
Write \(M=M_{1,K}^{1+h}\). Fix \(R>1\) and let \(u\in L^p\) be a
probability density supported on any cube of side \(R\). We may take
\(\delta>0\), since the case \(p=1\) follows from \eqref{eq:joint-L1}.
We impose no bound on \(\norm u_p\). Both \(Mu\) and \(A_ru\),
\(1\le r\le1+h\le2\), are bounded by \(1/|K|\) and supported on a
common enlarged cube of volume bounded in terms of \(K,R\).
By \eqref{eq:pos-path} and the zero mass of \(B_r\),
\begin{equation}\label{eq:crit-mass}
 0\le \int(Mu-Au)\dd x\le\int_1^{1+h}J_r(u)\dd r\le nh .
\end{equation}
Here and below \(H\) also denotes the integral of \(t\log t\) for
outputs of arbitrary mass. By \eqref{eq:crit-mass} and \eqref{eq:path}, both \(Mu\) and \(A_ru\)
differ from \(Au\) by at most \(2nh\) in \(L^1\).
Uniform continuity of \(t\log t\) on the common bounded range gives
\[
 |H(Mu)-H(Au)|+\sup_{1\le r\le1+h}|H(A_ru)-H(Au)|=o_{K,R}(1)
\]
uniformly in \(u\). To see this, split the domain according to
whether the pointwise difference is at most \(\sqrt h\) or exceeds \(\sqrt h\), and use the
\(L^1\) bound on the second set.

For the output use the uniform power expansion.
For the input use the global inequality \(t^{1+\delta}\ge t+\delta t\log t\).
Using \eqref{eq:crit-mass} we obtain
\begin{align*}
 \norm{Mu}_p^p-\norm u_p^p
 &\le \int_1^{1+h}J_r(u)\dd r-\delta D_1(u)+o_{K,R}(h)\\
 &=\int_1^{1+h}\bigl[J_r(u)-\lambda_h D_r(u)\bigr]\dd r
       +o_{K,R}(h).
\end{align*}
The errors here may depend on the fixed bound for \(\lambda_h\).
Set \(u_r(x)=r^nu(rx)\). Since \(A_su_r(x)=r^n A_{rs}u(rx)\),
differentiation at \(s=1\) gives \(B_1u_r(x)=r^{n+1}B_ru(rx)\)
in \(L^1\). The entropy terms acquire the same additive constant
\(n\log r\). Consequently
\[
 D_1(u_r)=D_r(u),\qquad J_1(u_r)=rJ_r(u).
\]
Since \(u_r\) is a compactly supported \(L^p\) probability density,
the extension of \eqref{eq:profile} by mollification gives
\[
 J_r(u)-\lambda_h D_r(u)
 \le J_1(u_r)-\lambda_h D_1(u_r)\le F_K(\lambda_h).
\]
The first inequality uses \(r\ge1\) and \(J_r(u)\ge0\).
By H\"older's inequality, \(\norm u_p^p\ge R^{-n\delta}\).
For fixed \(R\), \(R^{n\delta}=1+O_R(\delta)\). Since
\(0\le F_K\le n\) and \(\delta=O(h)\), division by \(\norm u_p^p\)
leaves the upper estimate valid to order \(o(h)\). Applying it to
\(u=f/\norm f_1\) gives, uniformly over nonzero nonnegative \(f\)
supported on a cube of side \(R\),
\begin{equation}\label{eq:crit-local}
 \norm{Mf}_p^p\le
 \bigl(1+hF_K(\lambda_h)+o_{K,R}(h)\bigr)\norm f_p^p .
\end{equation}

\emph{Removing the support restriction.}
Choose \(a>0\) with \(2K\subset[-a,a]^n\) and fix \(R>2a+1\).
Partition space into half-open cubes of side \(R\) with a common shift
\(z\in[0,R)^n\). Write \(f_j\) for the restrictions of \(f\ge0\) to
these cubes, extended by zero. Let \(E_z\) be the union of the strips
of width \(a\) on either side of all grid hyperplanes.
Outside \(E_z\) only one cube contributes at any given point. On \(E_z\)
at most \(2^n\) cubes contribute. By subadditivity and the inequality
for the \(p\)th power of a sum,
\[
 (Mf)^p\le \sum_j(Mf_j)^p+
 (1-2^{-n\delta})\mathbf1_{E_z}(Mf)^p .
\]
Indeed, on the strips H\"older's inequality gives
\((Mf)^p\le(\sum_j Mf_j)^p\le 2^{n\delta}\sum_j(Mf_j)^p\).
For each shift, integrate and apply \eqref{eq:crit-local} to every
nonzero piece. The sum of the input power integrals is $\norm f_p^p$.
Average over $z$ and apply Tonelli's theorem. Each point lies in
a strip with probability at most $2na/R$. The factor
$1-2^{-n\delta}\le n\delta\log 2$ therefore reduces the relative
boundary error to $O_K(\delta/R)$. Hence
\[
 (1-C_K\delta/R)\norm{Mf}_p^p
 \le \bigl(1+hF_K(\lambda_h)+o_{K,R}(h)\bigr)\norm f_p^p .
\]
Taking the supremum and the \(p\)th root, then letting \(h\downarrow0\)
with \(\lambda_h\to\lambda\), bounds the limit superior in
\eqref{eq:crit-limit} by \(F_K(\lambda)+C_K\lambda/R\).
Finally, let \(R\to\infty\). Pointwise domination gives the same upper
bound for the two-radius operator.
\end{proof}

In particular, the transition theorem includes the linear limit
\begin{equation}\label{eq:joint-linear}
 \frac{\norm{T_h}_{p\to p}-1}{h}\longrightarrow n
 \qquad\text{if }h\downarrow0,\quad (p-1)/h\to0 .
\end{equation}

\section{The Fourier variational principle}\label{sec:var}
For the classical restriction theorem for Fourier multipliers on lattices, see \cite{dL}.
Here duality retains the sign constraint in \eqref{eq:var}, and a
convolution representation gives the finite-period error \eqref{eq:rate}.

Write \(\mathcal A=A^*A\). The adjoints \(A^*,B_r^*\) are given
by convolution with \(\check\mu,\check\beta_r\), respectively.
We use the real \(L^2\) pairing \(\ip{\cdot}{\cdot}\) and the
unitary Euclidean Fourier transform with phase \(e^{-ix\cdot\xi}\).

\subsection{Multiplier estimates and radius comparison}

Write $m=m_K$, $e(\xi)=1-|m(\xi)|^2$, and $b_r(\xi)=\int e^{i\xi\cdot y}\dd\beta_r(y)$. The functions $m$ and $b_r$ take conjugate values at opposite frequencies, and $e$ is real and even. The multiplier of $A_r$ is $m(r\xi)$, so
\begin{equation}\label{eq:br}
 b_r(\xi)=\xi\cdot\nabla m(r\xi)=r^{-1}b_1(r\xi).
\end{equation}
This follows either by applying \eqref{eq:radius} to the bounded exponential or by differentiating the scalar radial formula.

\begin{lemma}\label{lem:symbol}
Uniformly for $1\le r\le2$ and $\xi\in\R^n$,
\begin{equation}\label{eq:symbol}
 e(\xi)\asymp_K\min\{|\xi|^2,1\},
 \qquad |b_r(\xi)|\le C_K e(\xi).
\end{equation}
Moreover,
\begin{equation}\label{eq:ratio}
 \lim_{r\to1}\sup_{\xi\ne0}
 \left|\frac{e(r\xi)}{e(\xi)}-1\right|=0.
\end{equation}
\end{lemma}

\begin{proof}
By symmetry, $e(\xi)=Q(\xi)+O_K(|\xi|^4)$ with
$Q(\xi)=\int(\xi\cdot y)^2\,d\mu(y)=|\xi|^2/(n+2)$.
Away from zero the phase is nonconstant on $K$, so $|m|<1$.
Compactness on annuli and the Riemann--Lebesgue lemma give the first comparison.
Centering in \eqref{eq:br} gives $|b_r|\le rQ$ and total variation
gives $|b_r|\le2n/r$. These estimates also hold for $1/2\le r\le2$.
Consequently $|\partial_r e(r\xi)|\le2|b_r(\xi)|\le C_K e(\xi)$,
which proves \eqref{eq:ratio} with error $O_K(|r-1|)$.
\end{proof}

On $\R^n$ write $\E(F)=\norm F_2^2-\norm{AF}_2^2$. Plancherel and \eqref{eq:symbol} imply
\begin{equation}\label{eq:plancherel}
 \begin{split}
 \norm{(I-\mathcal A)F}_2+\norm{B_rF}_2 &\le C_K\sqrt{\E(F)},\\
 |\ip{AF}{B_rF}| &\le C_K\E(F).
 \end{split}
\end{equation}
Indeed, $0\le e\le1$ and $|m b_r|\le C_K e$. The lack of a uniform positive lower bound for $e$ on all nonzero Euclidean frequencies motivates the convolution correction below.

\subsection{Periodic Fourier duality}\label{subsec:fourier}

For this subsection and the upper-bound argument, let $\V_{r,L}$ be defined by the same quotient as $\V_{K,L}$ with $B_r$ in the numerator and with the energy still formed using $A=A_1$. Write $\V_r=\sup_{L>0}\V_{r,L}$. Thus $\V_1=\V_K$. Put $\xi_k=2\pi k/L$.

\begin{lemma}\label{lem:dual}
For $1\le r\le2$,
\begin{equation}\label{eq:dual}
 \V_{r,L}^2=\sup_{\sigma:\T_L^n\to\{-1,1\}}
 \sum_{k\ne0}\frac{|b_r(\xi_k)|^2}{e(\xi_k)}
 |\widehat\sigma(k)|^2.
\end{equation}
The quantities $\V_r^2$ are bounded uniformly on $[1,2]$, $\V_1>0$, and
\begin{equation}\label{eq:vr}
 \lim_{r\downarrow1}\V_r^2=\V_1^2.
\end{equation}
\end{lemma}

\begin{proof}
Parseval gives $\E_{Q_L}(\varphi)=\sum_{k\ne0}e(\xi_k)|\widehat\varphi(k)|^2$.
Choose the sign of $B_r\varphi$ pointwise and interchange the two
suprema. For fixed $\sigma$, weighted Cauchy--Schwarz bounds
\[
 \left|\sum_{k\ne0}\overline{\widehat\sigma(k)}\,b_r(\xi_k)
 \widehat\varphi(k)\right|^2
 \le\E_{Q_L}(\varphi)\sum_{k\ne0}
 \frac{|b_r(\xi_k)|^2}{e(\xi_k)}|\widehat\sigma(k)|^2 .
\]
Fix a finite symmetric set $E$ of nonzero modes and let $S_E$
be the corresponding partial sum of the series in \eqref{eq:dual}.
If $S_E=0$, then $S_E\le\V_{r,L}^2$ is immediate. Otherwise set
$\widehat\varphi(k)=\overline{b_r(\xi_k)}\widehat\sigma(k)/e(\xi_k)$
on $E$ and zero elsewhere. Conjugate symmetry gives a real polynomial
with energy $S_E>0$ and pairing $\av_{Q_L}\sigma B_r\varphi=S_E$.
Since $\av_{Q_L}|B_r\varphi|\ge S_E$, its squared quotient is at least
$S_E$. Exhausting the nonzero modes proves \eqref{eq:dual}. We use Borel versions of signs
throughout. Boundedness follows from \eqref{eq:symbol} and Parseval.
Since $b_1=-Q+O_K(|\xi|^4)$, testing on low-frequency cosines proves positivity.

Under $\sigma(x)\mapsto\sigma(rx)$ the period becomes $L/r$ and
the coefficients are unchanged. By \eqref{eq:br} the weight at $\xi_k$
equals the weight for $r=1$ at $r\xi_k$ times
$r^{-2}e(r\xi_k)/e(\xi_k)=1+O_K(r-1)$ uniformly as $r\downarrow1$.
Taking suprema yields $\V_r^2=\V_K^2+O_K(r-1)$, hence \eqref{eq:vr}.
\end{proof}
\begin{example}[The interval]
Here $m(\xi)=\sin\xi/\xi$ and $b_r(\xi)=(\cos(r\xi)-m(r\xi))/r$.
At $\xi=2\pi j$, $b_1=1$ but $b_{1+1/(2j)}\to-1$, so rescaling the period avoids
this obstruction to uniform convergence. At period
two, $\Gamma_K(\pi k)=1$ for $k\ne0$. The sign energy is
$1-|\widehat\sigma(0)|^2$, proving $\V_{K,2}^2=1$.
\end{example}

\subsection{Cancellation in convolution powers}
For any finite signed measure $\omega$ use the convention
$T_\omega f(x)=\int f(x+z)\dd\omega(z)$.
Let $P=\check\mu*\mu$, so $T_P=A^*A$. Write $P^{*0}=\delta_0$.
The measure $P$ is centered, compactly supported and has a continuous
density that is positive near zero by the overlap formula.

\begin{lemma}\label{lem:smooth}
Suppose a signed measure $\rho$ has uniformly bounded total variation
and support in a fixed ball, and annihilates all monomials of degree
less than $k$, where $k=3$ or $4$. For $l\ge1$,
\[
 \norm{\rho*P^{*l}}_{\TV}\le C l^{-k/2},\qquad
 \int |z|\dd|\rho*P^{*l}|(z)\le C l^{(1-k)/2}.
\]
The constants depend only on these bounds, $k$ and $K$.
\end{lemma}
\begin{proof}
Write $P=\theta g\,\dd x+(1-\theta)Q$, with $0<\theta<1$, where
$g$ is the normalized square of an even smooth bump supported in the
region where the density is positive and $Q$ is a probability. Both components are
centered and have bounded support. For a random vector $Z$ of density
$g$, put $S_i(Z)=\partial_i g(Z)/g(Z)$ on $\{g>0\}$ and zero elsewhere.
Then $\mathbb E S_i=0$ and $\mathbb E S_i^2<\infty$ by the square
construction.

Condition on the number $m$ of smooth factors among $l$ trials. The
event $m<\theta l/2$ has exponentially small probability
by Markov's inequality applied to $e^{-tm}$ for small fixed $t>0$.
Its contribution is negligible by the total variation
bound and the support bound of radius $O(1+l)$. Otherwise split the $m$ smooth variables into $k$
disjoint blocks $I_a$ of size at least $c l$, for large $l$. Denote
the density of the sum $Z_{\rm tot}$ of all $l$ variables by $u$.
For any $k$ coordinate derivatives $i_1,\ldots,i_k$,
the signed measure $(\partial_{i_1}\cdots\partial_{i_k}u)\dd x$
is the law of $Z_{\rm tot}$ weighted by
\[
 W=\prod_{a=1}^k\left(\frac1{|I_a|}\sum_{j\in I_a} S_{i_a}(Z_j)\right).
\]
To obtain this formula, differentiate one factor in each block and average
the resulting convolution identities. Independence and centering give
$\mathbb E W^2\le C l^{-k}$ and $\mathbb E|Z_{\rm tot}|^2\le C l$.
Cauchy--Schwarz gives both asserted bounds for
the derivative measure. In $u(x-z)$ expand in $z$ to order $k-1$ with integral
remainder and integrate against $\rho$. All polynomial terms vanish.
The remaining derivatives are translated by bounded vectors, which
preserves the two estimates up to constants since $|x+w|\le|x|+|w|$.
Average over $m$ and enlarge the constants for bounded $l$.
\end{proof}

\subsection{A bounded convolution correction}
Take $J=B_r$ or $J=J_h=(A_{1+h}-A)/h$. For either choice
let $j$ be the multiplier of $J$ and let $V(J)^2$ be the supremum
over all periods and signs in \eqref{eq:var} with weight
$|j|^2/e$ off zero and zero at the origin. Thus $V(B_r)=\V_r$.
Take $1\le r\le2$, $0<h\le1$. Denote the kernel of $J$ by $\beta$.
Its support and total variation are uniformly bounded by the radius
formula and $J_h=h^{-1}\int_1^{1+h}B_r\dd r$. The operator integral is taken in
the strong sense on each $L^p$, $1\le p<\infty$, and the corresponding kernel integral is
understood weakly against continuous test functions. Let $a=r$ for $B_r$
and $a=1+h/2$ for $J_h$. If $\Sigma=\int yy^\top\dd\mu(y)$, then
$\int yy^\top\dd\beta(y)=2a\Sigma$ by differentiating or taking a difference quotient of
$r^2\Sigma$. Both the mass and first moment of $\beta$ vanish.
Consequently
\[
 R=\check\beta+a(\delta_0-P)
\]
annihilates all monomials through degree two, since the second
moment of $P$ is $2\Sigma$. Define a signed measure and an operator by
\[
 U=-a\delta_0+\sum_{l\ge0}R*P^{*l},\qquad U f=T_U f .
\]
Lemma~\ref{lem:smooth} gives absolute convergence in total variation
and a uniform bound. Telescoping gives
$(I-A^*A)U=J^*$. Off zero the multiplier of $U$ is $\overline j/e$.
For $y\in K$ put $D_y=(\delta_y-\mu)*U$. Since
$(\delta_y-\mu)*R$ annihilates all monomials through degree three
by the binomial formula, the case $k=4$ gives
\begin{equation}\label{eq:moment}
 \sup_{J,\,y\in K}\int (1+|z|)\dd|D_y|(z)<\infty .
\end{equation}
For a Borel sign $\sigma$ set $H(x,y)=T_{D_y}\sigma(x)$ and
$W(x)=\int H(x,y)^2\dd\mu(y)$. Both are uniformly bounded.
On a torus, Parseval gives
\[
 \av_{Q_L} W=\sum_{k\ne0}\frac{|j(\xi_k)|^2}{e(\xi_k)}
           |\widehat\sigma(k)|^2\le V(J)^2,
 \qquad \xi_k=2\pi k/L ,
\]
since
$\int|e^{i\xi\cdot y}-m(\xi)|^2\dd\mu(y)=e(\xi)$, with zero
contribution from constants. For any cube $Q$ of side $L\ge1$,
periodize $\sigma|_Q$ along its edges and form $W^{\rm per}$.
Radiality of the ball multipliers preserves the estimate under
rotations. Comparing the two weights gives
\[
 \frac1{|Q|}\int_Q |W-W^{\rm per}|
 \le C_K\int\!\!\int \min(1,C_n|z|/L)\dd|D_y|(z)\dd\mu(y)
 \le C_K/L.
\]
Indeed, the two signs can differ at $x+z$ only when this point leaves
$Q$, and the displayed minimum bounds the relative volume of
such $x$. We used the uniform bound for $H$ to compare squares.

Taking $J=B_1$ in this argument gives the stronger local estimate
$\av_Q W\le\V_{K,L}^2+C_K/L$ for any sign function. Apply this
to an arbitrary periodic sign of period $P_0$ and integrate over
the center of $Q$ on the original torus. Translation invariance
recovers the energy of the original sign on the left. Taking the two
suprema proves \eqref{eq:rate}, completing Theorem~\ref{th:variational}.

\subsection{A weighted estimate with a dyadic decomposition}
We now pass from cube averages to weighted integrals.
At each dyadic scale we retain the difference between the upper bound and the cube average.

\begin{lemma}\label{lem:weighted}
Suppose $0\le W\le C$, $0\le v\le C$ and
$\av_Q W\le v+C/L$ on every cube of side $L\ge1$.
If $\norm g_2\le 2$ and $\norm{\tau_zg-g}_2\le t(1+|z|)$, then
\begin{equation}\label{eq:weight}
 \int |g|^2 W\dd x\le v\norm g_2^2+C' t^{2/3},
\end{equation}
where $C'$ depends only on $C,n$.
\end{lemma}
\begin{proof}
We may take $0<t<1$, by increasing the constant or passing to a limit.
Write $E_j$ for averaging on the nested dyadic cubes of side $2^j$,
$j\ge0$. Integrating translation differences over each cube gives
$\norm{g-E_jg}_2\lesssim 2^jt$. Indeed the squared norm is bounded by
$2^{-jn}\int_{[-2^j,2^j]^n}\norm{\tau_zg-g}_2^2\dd z$.
Put $W_j=E_jW$ and $d_j=\int |g|^2(W_j-v)$. The original excess
differs from $d_0$ by $O(t)$, by replacing $g$ by $E_0g$ in the
pairing with $W-W_0$. We may assume $d_0>0$.

Let $R_j=v+C2^{-j}-W_j\ge0$, so that $E_{j+1}R_j=v+C2^{-j}-W_{j+1}$.
The two quantities $\norm{g\sqrt{R_j}}_2$ and
$\norm{g\sqrt{E_{j+1}R_j}}_2$ coincide after replacing
$g$ by $E_{j+1}g$. Their difference is thus $O(2^jt)$, since both
weights are bounded. Squaring and using the first norm bound gives
\[
 |d_{j+1}-d_j|\lesssim
  2^jt\sqrt{C2^{-j}\norm g_2^2-d_j}+2^{2j}t^2 .
\]
Choose $2^m\asymp t^{-2/3}$ and set $D_*=\max_{0\le j\le m}|d_j-d_0|$.
Since $-d_j\le D_*$, summing the geometric series yields
\[
 D_*\lesssim 2^{m/2}t+2^mt\sqrt{D_*}+2^{2m}t^2.
\]
Absorbing this term gives $D_*\lesssim t^{2/3}$. Finally
$d_0\le d_m+D_*\le C2^{-m}\norm g_2^2+D_*$.
\end{proof}

\section{The sharp quadratic coefficient}\label{sec:quadratic}
\begin{theorem}[Uniform quantitative estimates]\label{th:quant}
Let $1<p<\infty$, $\delta=p-1$, $\rho=h+h/\delta$ and
$J_h=(A_{1+h}-A)/h$. For $\rho$ sufficiently small depending only
on $K$, one has
\begin{equation}\label{eq:quant}
 \begin{aligned}
 \left|\frac{\delta}{h^2}(\norm{P_{h,K}}_{p\to p}-1)
                 -\frac{V(J_h)^2}{8}\right|&\le C_K\sqrt\rho,\\
 \frac{\delta}{h^2}(g_{p,K}(1+h)-1)&\le\frac{\V_K^2}{8}+C_K\sqrt\rho .
 \end{aligned}
\end{equation}
Moreover, $V(J_h)^2\to\V_K^2$ as $h\downarrow0$. For $n\ge2$ and
$0<h\le1$, we have $|V(J_h)^2-\V_K^2|\le C_Kh$.
Under the same smallness assumption on $\rho$, if $1<p\le h^{-1/2}$,
both error terms in \eqref{eq:quant} can be replaced by $C_K(\rho+hp)$.
\end{theorem}
We prove this theorem and Theorem~\ref{th:main} together.
\subsection{The Young deficit and translation stability}

For $0<q<1$ and $a,b\ge0$ define the homogeneous deficit
\[
 d_q(a,b)=q a^2+(1-q)b^2-a^{2q}b^{2(1-q)}.
\]
The powers vanish at zero. For stability estimates for H\"older's inequality in terms of the $L^2$ distance between power transforms, see \cite{Aldaz}. We record the scalar bounds in the form used here.

For all $0<q<1$, $s=1-q$, $a,b\ge0$, we have
\begin{align}
 d_q(a,b)&\ge qs(a-b)^2,\label{eq:coerce}\\
 |b^{2s}(a^{2q}-b^{2q})-2qb(a-b)|&\le C(a-b)^2.\label{eq:linearize}
\end{align}
For positive $a,b$ use concavity of $d_q$ in $q$, its vanishing
at the endpoints and $d_{1/2}=(a-b)^2/2$ to get the first
inequality. For the second, divide by $b^2$ and set $t=a/b$.
On $[1/2,3/2]$ the second derivative of $t^{2q}$ is bounded
uniformly in $q$. Outside this range $1+t^2\lesssim(t-1)^2$.
On the axes both inequalities follow directly.
\begin{lemma}\label{lem:translations}
Suppose $F,G\in L^2(\R^n)$ and put
\begin{equation}\label{eq:D}
 D=\int\norm{\tau_y F-G}_2^2\dd\mu(y).
\end{equation}
Then
\begin{equation}\label{eq:D-id}
 D=\E(F)+\norm{AF-G}_2^2.
\end{equation}
For each fixed $R>0$,
\begin{equation}\label{eq:stability}
 \sup_{z\in RK}
 \big(\norm{\tau_zF-G}_2+\norm{\tau_zG-G}_2\big)
 \le C_{K,R}\sqrt D.
\end{equation}
\end{lemma}

\begin{proof}
For \eqref{eq:D-id}, expand the square inside \eqref{eq:D}, use $\norm{\tau_yF}_2=\norm F_2$, and complete the square with $AF$. Choose $a>0$ such that $B(0,a)\subset K$. For $|z|\le a$, the set $K\cap(K-z)$ contains $B(-z/2,a/2)$. For each $y$ in the intersection,
\[
 \norm{\tau_z F-F}_2^2=\norm{\tau_{y+z}F-\tau_yF}_2^2
 \le 2\norm{\tau_{y+z}F-G}_2^2+2\norm{\tau_yF-G}_2^2.
\]
Integrate over the intersection. The integral of each term on the right is bounded by $2|K|D$, so $\norm{\tau_zF-F}_2^2\le C_KD$ for $|z|\le a$. A shift in $RK$ can be written as a sum of a bounded number, depending only on $K,R$, of shifts of length at most $a$. Telescoping gives the bound for $\tau_zF-F$. Also $\norm{AF-G}_2\le\sqrt D$, and averaging the bound for $\tau_yF-F$ over $K$ controls $\norm{F-AF}_2$. The triangle inequality now bounds each of the two terms in \eqref{eq:stability}.
\end{proof}

The estimate applies to shifts in any fixed bounded set, since $K$ contains a neighborhood of zero. This avoids any pointwise comparison of surface and volume integrals. The order $\sqrt D$ holds uniformly over all shifts in the support of $\beta_r$ for $1\le r\le2$.

\subsection{Linearization of the radius derivative}
Fix $1<p<\infty$, put $p'=p/(p-1)$, and let $q=1/p$. For nonnegative $f,v$ with $\norm f_p=\norm v_{p'}=1$, set
\begin{equation}\label{eq:dualpair}
 F=f^{p/2},\qquad G=v^{p'/2},\qquad
 \Dy=\int\!\int d_q(F(x+y),G(x))\dd x\dd\mu(y).
\end{equation}
Then $\norm F_2=\norm G_2=1$, $f=F^{2q}$ and $v=G^{2(1-q)}$. Use $D$ from \eqref{eq:D}. By translation invariance, H\"older's inequality and \eqref{eq:coerce},
\begin{equation}\label{eq:dualdef}
 \begin{gathered}
 \int vAf=1-\Dy,\\
 \Dy\ge q(1-q)D,\quad 0\le D\le4.
 \end{gathered}
\end{equation}
We next compare the radius derivatives of $f$ and $F$.

\begin{lemma}\label{lem:linearization}
There are jointly measurable versions such that, for $1\le r\le2$,
\begin{equation}\label{eq:expand}
 \begin{gathered}
 vB_rf=2qG B_rF+\mathcal R_r,\\
 \norm{\mathcal R_r}_1\le C_KD,\quad
 \int v|B_rf|\le C_K\sqrt D .
 \end{gathered}
\end{equation}
The identities in $x$ hold almost everywhere for each $r$, and almost everywhere in the product variables.
\end{lemma}

\begin{proof}
Subtract $G(x)^{2q}$ from the integrand in the convolution defining $B_rf$, using the zero mass of $\beta_r$. Apply \eqref{eq:linearize} with $a=F(x+y)$ and $b=G(x)$. The linear term integrates to $2qG(x)B_rF(x)$, by the same zero-mass identity. The absolute integral of the remainder is at most
\[
 C\int\norm{\tau_yF-G}_2^2\dd|\beta_r|(y)\le C_KD,
\]
by \eqref{eq:stability} on $2K$ and the variation bound. The defining convolutions are jointly measurable by the kernel formula \eqref{eq:radius}. Their difference is therefore jointly measurable as well. The stability and variation estimates above give absolute integrability. Finally $\norm G_2=1$, and \eqref{eq:plancherel} and \eqref{eq:D-id} give $\norm{B_rF}_2\le C_K\sqrt D$. Since $D\le4$, the second bound in \eqref{eq:expand} follows.
\end{proof}

\subsection{The sharp upper bound}
To prove the upper bound uniformly
throughout the quadratic regime, write
\[
 \delta=p-1,\quad q=1/p,\quad s=1-q,\quad
 \rho=h/s=h+h/\delta,\quad \zeta=h^2/\delta=qh\rho .
\]
First suppose $p\le h^{-1/2}$ and $\rho$ is sufficiently small
depending on $K$. In this range $h/(qs)=hp^2/(p-1)
=h(p+1)+h/\delta\le 2\sqrt h+\rho$.

Choose a normalized nonnegative dual pair as in \eqref{eq:dualpair},
within $h\zeta$ of the norm of $T_h$, which is at least one.
Write $X(x,y)=F(x+y)-G(x)$. Let $\mathbb E_J$ denote normalized
integration over $J=B_r$ for $1\le r\le1+h$ in the full case,
and evaluation at $J=J_h$ in the endpoint case. Then
\begin{equation}\label{eq:gain}
 \int vT_h f\le 1-\Dy+qh\,\mathbb E_J\int G|JF|\dd x+C_K hD .
\end{equation}
For this inequality, apply \eqref{eq:pos-path} for the full interval and the
identity $P_{h,K}f=Af+h(J_h f)_+$ for the two endpoints.
Use \eqref{eq:expand}, also valid for $J_h$ by averaging the
linearization before taking positive parts. The signed part of
$2(JF)_+=|JF|+JF$ costs $O_K(D)$ in its pairing with $G$, since
\[
 |\ip G{JF}|\le |\ip{AF}{JF}|+\norm{G-AF}_2\norm{JF}_2\le C_K D
\]
by \eqref{eq:plancherel} and \eqref{eq:D-id}.
Thus $qsD\le C_K qh\sqrt D+C_KhD+h\zeta$. Since $h/(qs)$ is small,
absorb the $hD$ term and divide by $qs$. This gives
$D\le C_K\rho\sqrt D+2h\rho^2$, hence $D=O_K(\rho^2)$.
Telescoping \eqref{eq:stability} in displacements of length at most
one gives $\norm{\tau_zG-G}_2\le C_K(1+|z|)\rho$.

For $\sigma=\operatorname{sgn}(JF)$, with value one at zero,
use the operators in Section~\ref{sec:var}. We have
\begin{equation}\label{eq:pairing}
 \int G|JF|\dd x
 =\iint X(x,y)\,T_{D_y}(G\sigma)(x)\dd x\dd\mu(y).
\end{equation}
Indeed the second factor is $w(x+y)-Aw(x)$ for $w=U(G\sigma)$.
Its $y$-mean vanishes, and the remaining pairing equals
$\ip{F}{(I-A^*A)w}=\ip{JF}{G\sigma}$. The products are
integrable by Cauchy--Schwarz. Minkowski and \eqref{eq:moment} give
\[
 \norm{T_{D_y}(G\sigma)-G H(\cdot,y)}_2
 \le\int\norm{\tau_zG-G}_2\dd|D_y|(z)\le C_K\rho .
\]
This substitution introduces an error of $O_K(\rho^2)$ in \eqref{eq:pairing}.
The function $r\mapsto V(B_r)^2$ is lower semicontinuous
as a supremum of continuous finite Fourier sums. The integrands in
the averaged estimates can be taken jointly measurable. Indeed, finite convolution sums are integrals against
products of the fixed measures $\mu,\nu$ and their reflections with
continuous dilation and translation parameters. For the bounded sign
the series converges uniformly by Lemma~\ref{lem:smooth}. For
$G\sigma$ it converges in $L^2$ with uniformly summable norms,
both in space and on the product space with the radius probability measure. Hence Fubini
applies to the pairings with $X$.

For all $0<q<1$, $a,b\ge0$ and $|H|\le C_K$ we claim
\begin{align}
 qh bH(a-b)-d_q(a,b)
 &\le \frac{qh^2}{8s}b^2 H^2+C_Kqs\rho^3 b^2
       -\frac{qs}8\left(a-b-\frac{\rho}4 bH\right)^2 .
 \label{eq:square}
\end{align}
Choose $M$ larger than twice the uniform bound for $|H|$ plus two.
If $|a-b|\ge M\rho b$, then \eqref{eq:coerce} bounds the left side
of \eqref{eq:square} by $-qs(a-b)^2/2$. The expression inside the
square has absolute value at most $2|a-b|$ in this case. Otherwise
$b>0$ and $|t|=|a/b-1|\le M\rho\le 1/2$. The third derivative
of $(1+t)^{2q}$ is bounded by $Cqs$ there, so
$d_q(1+t,1)=2qs\,t^2+O(qs|t|^3)$. Complete the square in
$qhHt-2qs\,t^2$ to conclude.

With $\norm{\cdot}_*$ denoting the $L^2$ norm in $\dd x\dd\mu(y)$
and the probability average $\mathbb E_J$, put $Y=GH$ and
$e_J=\norm{X/\rho-Y/4}_{L^2(dx\,d\mu)}$ for each fixed $J$.
Inserting \eqref{eq:pairing} and \eqref{eq:square} in \eqref{eq:gain} gives
\begin{equation}\label{eq:upper}
 \frac{\int v T_h f-1}{\zeta}
 \le \tfrac18\norm Y_*^2-\tfrac18\mathbb E_J e_J^2
       +O_K(\rho+hp).
\end{equation}
Indeed $qh\rho^2/\zeta=\rho$, $qs\rho^3/\zeta=\rho$ and
$hD/\zeta=O_K(h/(qs))=O_K(\rho+hp)$.
The same estimate holds for a tolerance $o(\zeta)$ in selecting the
pair, since $D=O_K(\rho^2)$ still holds.

The negative square allows us to sharpen the localization estimate.
For fixed $J$ write $u=U\sigma$ and set
\[
 F_0=F-\tfrac14\rho Gu,\qquad G_0=G-\tfrac14\rho G Au .
\]
The total variation bound for $U$ gives $\norm u_\infty\le C_K$.
Since $H(x,y)=u(x+y)-Au(x)$,
\begin{align*}
 F_0(x+y)-G_0(x)
 &= X(x,y)-\tfrac14\rho Y(x,y)\\
 &\quad-\tfrac14\rho[G(x+y)-G(x)]u(x+y).
\end{align*}
Its $L^2(dx\,d\mu)$ norm is at most $\rho e_J+C_K\rho^2$.
Applying Lemma~\ref{lem:translations} to this pair and telescoping gives
\[
 \norm{\tau_zG_0-G_0}_2\le C_K(1+|z|)(\rho e_J+\rho^2).
\]
Apply Lemma~\ref{lem:weighted} to $G_0$ and the weight $W$ of
Section~\ref{sec:var}, taking $v=V(J)^2$ in that lemma.
Since $\norm{G_0-G}_2\le C_K\rho$, we obtain
\begin{align*}
 \int G^2W\dd x
 &\le V(J)^2+C_K\rho+C_K(\rho e_J+\rho^2)^{2/3}\\
 &\le V(J)^2+C'_K\rho+\tfrac12 e_J^2 .
\end{align*}
In the last line, use Young's inequality to bound
$C_K\rho^{2/3}e_J^{2/3}$ by $e_J^2/2+C'_K\rho$. The negative square
in \eqref{eq:upper} absorbs this contribution after averaging in $J$.
We obtain
\begin{equation}\label{eq:improved-upper}
 \frac{\norm{T_h}_{p\to p}-1}{\zeta}
 \le \tfrac18\mathbb E_J V(J)^2+C_K(\rho+hp)
 \qquad (1<p\le h^{-1/2})
\end{equation}
for small $\rho$, upon using the original tolerance $h\zeta$.
For the full interval $\mathbb E_J V(J)^2\le\V_K^2+O_K(h)$
by the proof of \eqref{eq:vr}.
In particular $\rho+hp\lesssim\sqrt\rho$ in this range.

For $p>r_0=h^{-1/2}$ Jensen's inequality gives
$T_h f\le (T_h(|f|^{p/r_0}))^{r_0/p}$. Thus
\[
 \frac{p-1}{h^2}(\norm{T_h}_{p\to p}-1)
 \le \frac{r_0}{r_0-1}\frac{r_0-1}{h^2}
           (\norm{T_h}_{r_0\to r_0}-1).
\]
Here $\|T_h\|_{p\to p}\le\|T_h\|_{r_0\to r_0}^{r_0/p}$ and
$x^{r_0/p}-1\le(r_0/p)(x-1)$ for $x\ge1$.
The prefactor is $1+O(\sqrt h)$ and $h+h/(r_0-1)=O(h)$.
This proves the upper estimates in \eqref{eq:quant} for all $p$.

\subsection{Test functions for the lower bound}
For $J=J_h$ choose a periodic sign of energy $S\ge V(J)^2-h$.
Write $\langle\cdot\rangle$ for the normalized periodic average.
Put $\varphi=U\sigma-\langle U\sigma\rangle$, a real test function
bounded uniformly in $h$ and the period. By Parseval,
\[
 \langle\varphi^2\rangle-\langle(A\varphi)^2\rangle=S
 =\langle\sigma J\varphi\rangle,\qquad
 \langle(J\varphi)_+\rangle=\tfrac12\langle|J\varphi|\rangle\ge S/2 .
\]
Take $t=h/(2\delta)$, $w=1+t\varphi$, so $pt=\rho/2$ is small.
Then $P_{h,K}w=1+tA\varphi+ht(J\varphi)_+$ exactly.
For $p>1$ and $|pu|\le1/2$, the bound
$|p-2|(1+v)^{p-3}\lesssim p$ for $|v|\le|u|$ gives
\[
 (1+u)^p=1+pu+\tfrac12p\delta u^2+O(p^2\delta|u|^3).
\]
The difference of the two power integrals for $P_{h,K}w$ and $w$
therefore equals
\[
 pht\langle(J\varphi)_+\rangle-\tfrac12 p\delta t^2S
      +O_K(p\delta ht^2+p^2\delta t^3).
\]
Here $J\varphi$ is uniformly bounded. The remainder is $O_K(p\zeta\rho)$,
$\langle w^p\rangle=1+O_K(p\zeta)$ and $p\zeta=h\rho$.
Using $(1+x)^{1/p}=1+x/p+O(x^2/p)$ for $|x|\le1/2$ gives
\[
 \frac{\langle(P_{h,K}w)^p\rangle^{1/p}}{\langle w^p\rangle^{1/p}}
 \ge 1+\zeta S/8-O_K(\zeta\rho).
\]
Transference bounds this ratio by the $L^p(\R^n)$ operator norm of
$P_{h,K}$ (see \cite{Kosz} for sharp constants under transference).
For completeness, cut off $w$ on a large cube of side an
integer multiple of its period. Inside the cube the output agrees with the periodic
output except in a boundary strip of bounded width.
Divide the power integrals by the cube volume and let its side tend
to infinity. The same test argument applies to the full interval.
This proves the lower estimate for $P_{h,K}$.

As $h\downarrow0$, $V(J_h)^2\to\V_K^2$. The upper limit follows
from Jensen's inequality applied to the multiplier and the bound on $V(B_r)^2$.
For the lower limit, use pointwise convergence of the multipliers
on each fixed lattice, Fatou's lemma and then the supremum over
signs and periods. Since $M_{1,K}^{1+h}\ge P_{h,K}$, we have proved
\begin{equation}\label{eq:joint-quadratic}
 \frac{\delta}{h^2}(\norm{T_h}_{p\to p}-1)\longrightarrow\V_K^2/8
 \qquad(h\downarrow0,\ h/\delta\to0).
\end{equation}

\subsection{A rate for balls}
For the unit ball let $u=|\xi|$ and $S_n(t)$ be the average of
$e^{it\theta_1}$ on the unit sphere. The radius formula gives
$b_r(\xi)=n(S_n(ru)-m(r\xi))/r$. For $t\ge1$ and $n\ge2$,
\[
 |S_n(t)|+|S_n'(t)|\le C_n t^{-1/2}.
\]
Indeed, their integral representations on $[-1,1]$ have amplitudes proportional to
$(1-x^2)^{(n-3)/2}$ and $ix(1-x^2)^{(n-3)/2}$. For $n\ge3$
these have bounded variation. For $n=2$, remove the two endpoint
intervals of length $1/t$ at a cost $O(t^{-1/2})$ and integrate by
parts on the remainder, where both the supremum and the variation are $O(\sqrt t)$.
Integration in the radial variable gives $|m(r\xi)|\le C_n u^{-1/2}$
for $u\ge1$. Hence $|b_r|\le C_n u^{-1/2}$ and
$|\partial_r b_r|\le C_n u^{1/2}$ there. For $u\le1$, both are
$O_n(u^2)$ by centering and differentiation under the integral.

Writing $j_h=h^{-1}\int_1^{1+h}b_r\dd r$, we obtain
\[
 \sup_{\xi\ne0}\frac{\big||j_h(\xi)|^2-|b_1(\xi)|^2\big|}{e(\xi)}
 \le C_n h .
\]
Here we use $(|j_h|+|b_1|)|j_h-b_1|$ and $e\asymp_n\min(u^2,1)$.
Summing against the Fourier masses of a sign gives
$|V(J_h)^2-\V_K^2|\le C_n h$. The comparison $P_{h,K}\le M_{1,K}^{1+h}$
and the improved range of \eqref{eq:quant} imply \eqref{eq:ball}.
This completes the proofs of Theorems~\ref{th:main} and~\ref{th:quant}.
The spherical estimate above does not apply in dimension one.

\subsection{Energy of near extremizers}
\begin{corollary}\label{th:rigidity}
Let $h\downarrow0$ with $1<p=p(h)\le h^{-1/2}$ and $h/(p-1)\to0$.
Suppose $f_h$ is nonnegative and normalized in $L^p$, and its output norm is within
$o(h^2/(p-1))$ of the optimum for a compact selection containing
both endpoints. With $F=f_h^{p/2}$ and $\rho=ph/(p-1)$,
\[
 \frac{1-\norm{AF}_2^2}{\rho^2}\longrightarrow\frac{\V_K^2}{16}.
\]
\end{corollary}
\begin{proof}
Choose $v$ to be the norming functional of the selected output.
By \eqref{eq:joint-quadratic} the pairing with the full maximal
output is also within $o(\zeta)$ of the full norm. The initial bound
$D=O_K(\rho^2)$ gives $\|\tau_zG-G\|_2\le C_K(1+|z|)\rho$.
Applying Lemma~\ref{lem:weighted} directly to $G$ yields
$\norm Y_*^2\le\mathbb E_J V(J)^2+O_K(\rho^{2/3})=\V_K^2+o(1)$.
As $hp\le\sqrt h$, \eqref{eq:upper} now implies $\norm Y_*^2\to\V_K^2$ and $\norm{X/\rho-Y/4}_*\to0$.
The $y$-mean of $Y$ vanishes, so $\norm{AF-G}_2=o(\rho)$.
Now $D/\rho^2=\norm{X/\rho}_*^2\to\V_K^2/16$ and the claim
follows from \eqref{eq:D-id}.
\end{proof}

\section{Matching the exponent ranges}\label{sec:joint}
We first record a uniform two-sided bound
\begin{equation}\label{eq:joint-order}
 c_K\frac{h^2}{h+p-1}\le\norm{T_h}_{p\to p}-1
 \le C_K\frac{h^2}{h+p-1}
 \qquad(1\le p<\infty,\ 0<h<h_K).
\end{equation}
To prove this, first note that $F_K(\lambda)>0$ at every finite $\lambda$. To see this,
take a nonconstant mean-zero smooth periodic
$\varphi$ with $\av |B\varphi|>0$ by Lemma~\ref{lem:dual}.
Here the integral average is over a period. For $w=1+t\varphi$
with small $t>0$, the periodic version of the fixed-test lower bound
in Theorem~\ref{th:finite} gives
\[
 F_K(\lambda)\ge
 \tfrac12 t\av|B\varphi|-\lambda\big(\av w\log w-\av Aw\log(Aw)\big).
\]
First apply the periodic cutoff argument of Section~\ref{sec:quadratic}
for each $h$ with $p=1+\lambda h$, then expand the two power
integrals on the torus for fixed $t$. The entropy difference is
$O_\varphi(t^2)$ by Taylor's formula, which proves strict positivity.
If \eqref{eq:joint-order} failed, a sequence $h\downarrow0$ would
have normalized increments tending to zero or infinity. Passing to
a subsequence along which $(p-1)/h$ converges in $[0,\infty]$ contradicts
Theorem~\ref{th:finite} for a finite limit and \eqref{eq:joint-quadratic}
for an infinite limit.
\subsection{Matching the two limits}
\begin{proof}[Proof of Theorem~\ref{th:profile}]
By \eqref{eq:joint-order} and \eqref{eq:crit-limit},
\(c_K/(1+\lambda)\le F_K(\lambda)\le C_K/(1+\lambda)\).
A nonincreasing convex function that is positive and tends to zero
must be strictly decreasing, since constancy on any nontrivial interval would
force constancy on the entire remaining half-line.

In fact, in every dimension $n\ge1$ we have
\begin{equation}\label{eq:profiletail}
 F_K(\lambda)=\frac{\V_K^2}{8\lambda}+O_K(\lambda^{-2})
 \qquad(\lambda\to\infty).
\end{equation}
Fix $\lambda$ sufficiently large and let $h\downarrow0$ with
$p=1+\lambda h$. Then $p\le h^{-1/2}$ eventually and
$\rho=h+1/\lambda$ lies in the range of Theorem~\ref{th:quant}.
Its two-sided estimate for the endpoint operator gives
\[
 \left|\lambda\,\frac{\norm{P_{h,K}}_{p\to p}-1}{h}
             -\frac{V(J_h)^2}{8}\right|
 \le C_K\left(h+\frac1\lambda+hp\right).
\]
By Theorem~\ref{th:finite} and $V(J_h)^2\to\V_K^2$, letting the
interval shrink gives $|\lambda F_K(\lambda)-\V_K^2/8|\le C_K/\lambda$.
This proves \eqref{eq:profiletail} and the limit in \eqref{eq:crit-ends}.
Since $\lambda$ is fixed when $h$ tends to zero, convergence of the
secant energies suffices even in dimension one.

Finally, along any sequence $h_j\downarrow0$
and \(p_j\ge1\) there is a subsequence on which \((p_j-1)/h_j\)
converges in \([0,\infty]\). For a finite limit, use
\eqref{eq:crit-limit} and continuity and positivity of \(F_K\).
For an infinite limit, use \eqref{eq:joint-quadratic} and
\eqref{eq:crit-ends}. In both cases the ratio in \eqref{eq:relative}
tends to one on the subsequence. Failure of uniform convergence
would give a sequence on which the absolute error is bounded below
by a fixed positive number, contradicting this conclusion.
\end{proof}
\begin{corollary}\label{cor:all-radii}
As \(h\downarrow0\), uniformly over all \(1\le p<\infty\),
\[
 0\le g_{p,K}(1+h)-\norm{P_{h,K}}_{p\to p}
     =o\!\left(\frac{h^2}{h+p-1}\right).
\]
\end{corollary}
\begin{proof}
Subtract the two estimates in \eqref{eq:relative} and use
\(F_K(\lambda)\le C_K/(1+\lambda)\).
\end{proof}

\subsection{An entropy characterization of the coefficient}

For \(t>0\) put
\[
 U_K(t)=\sup\{J_1(u):D_1(u)\le t\},
\]
where \(u\) ranges over smooth compactly supported probability densities
as in \eqref{eq:profile}.

\begin{theorem}[Sharp entropy constraint]\label{th:frontier}
For every \(t>0\),
\begin{equation}\label{eq:dual-entropy}
 U_K(t)=\inf_{\lambda\ge0}\bigl(F_K(\lambda)+\lambda t\bigr).
\end{equation}
In particular,
\begin{equation}\label{eq:small-entropy}
 \lim_{t\downarrow0}\frac{U_K(t)}{\sqrt t}=\frac{\V_K}{\sqrt2}.
\end{equation}
At the opposite end,
\begin{equation}\label{eq:large-entropy}
 n-U_K(t)\asymp_K e^{-t/n}\qquad(t\to\infty).
\end{equation}
The same conclusions hold if the admissible class is enlarged to
compactly supported probability densities belonging to some \(L^s\),
\(s>1\).
\end{theorem}

\begin{proof}
The admissible set is nonempty at every \(t>0\) by the dilations
used in the proof of Theorem~\ref{th:finite}. The function \(U_K\)
is nondecreasing, bounded by \(n\), and concave. To verify concavity,
take two tests \(u,v\), and translate one far enough that the supports
of the inputs and their respective translates by \(-K\) form two
disjoint groups. For \(w=\theta u+(1-\theta)v\), \(0<\theta<1\),
\[
 J_1(w)=\theta J_1(u)+(1-\theta)J_1(v),\qquad
 D_1(w)=\theta D_1(u)+(1-\theta)D_1(v).
\]
Indeed, the derivative outputs have disjoint supports, and the mixing
term \(\theta\log\theta+(1-\theta)\log(1-\theta)\) cancels between
\(H(w)\) and \(H(Aw)\). Taking nearly optimal tests at two prescribed
budgets proves concavity.

For \(\lambda\ge0\), the definitions give
\[
 F_K(\lambda)=\sup_{s>0}\bigl(U_K(s)-\lambda s\bigr).
\]
For one inequality, use \(D_1(u)\le s\) in the restricted supremum,
and for the reverse inequality take \(s\downarrow D_1(u)\) for each test.
At any interior point \(t>0\), concavity gives a supporting line of
finite slope \(\lambda\), necessarily nonnegative by monotonicity.
For this slope the supremum is \(U_K(t)-\lambda t\), proving
\eqref{eq:dual-entropy}.

Let \(c=\V_K^2/8>0\). By \eqref{eq:crit-ends}, choosing
\(\lambda=\sqrt{c/t}\) gives \(U_K(t)\le(2\sqrt c+o(1))\sqrt t\).
For \(0<\varepsilon<c\), choose \(A_0>0\) such that
\(F_K(\lambda)\ge(c-\varepsilon)/\lambda\) for \(\lambda\ge A_0\).
On that range \(F_K(\lambda)+\lambda t\ge2\sqrt{(c-\varepsilon)t}\).
For \(\lambda\le A_0\) it is at least \(F_K(A_0)>0\).
This proves the matching lower limit.

For large \(t\), use \eqref{eq:dual-entropy} in the form
\(n-U_K(t)=\sup_{\lambda\ge0}(n-F_K(\lambda)-\lambda t)\).
Only \(0\le\lambda\le n/t\) can contribute a positive value.
By \eqref{eq:small-lambda}, throughout this interval the expression
is between \(\lambda(n\log(1/\lambda)-t-C_K)\) and
\(\lambda(n\log(1/\lambda)-t+C_K)\), with value zero at zero.
The lower and upper comparison functions attain their maxima at
\(\exp(-1-t/n-C_K/n)\) and \(\exp(-1-t/n+C_K/n)\), respectively.
Both points lie in the interval for large \(t\). Their maxima are \(n\) times the respective maximizers.
This proves \eqref{eq:large-entropy}. Mollification gives the same profile for the larger
class, so the duality argument applies unchanged.
\end{proof}

\section{Extremizers for the Gaussian sign energy}\label{sec:gauss}
Let $X$ be uniform on the torus and $Z$ an independent standard
Gaussian vector. The heat correlation of a periodic sign is
\[
 C_\sigma(t)=\mathbb E_{X,Z}[\sigma(X)\sigma(X+\sqrt{2t}\,Z)]
            =\int e^{-ts}\,d\nu_\sigma(s).
\]
Thus $(1-C_\sigma(t))/2$ is the noise sensitivity of the positive
set \cite{Neeman}. Differentiating for $t>0$ and applying Tonelli's theorem to the geometric series gives
$\int\Phi\,d\nu_\sigma=\sum_{m\ge1}C_\sigma''(m)$ with no
contribution from $s=0$. In Gaussian space
Borell \cite{Borell} proved that half-spaces maximize noise stability
at fixed measure and positive correlation, and Mossel and Neeman \cite{MN} proved
a quantitative stability theorem. Here the spatial distribution is uniform and the
volume fraction is unrestricted. The energy samples the second
derivative of the heat correlation at positive integers.

The stripe has a nonzero Fourier coefficient at every odd harmonic.
To prove Theorem~\ref{th:gaussian}, we therefore need a bound that is
sharp at all their squared frequencies. We first complete a square for
the inverse multiplier and choose the auxiliary field so that the square
vanishes on the stripe. Affine interpolation at pairs of harmonics
then separates a local expression from a nonlocal remainder.

Two divergence terms turn the local expression into the stripe value
minus a quadratic loss without changing its mean. The main estimate
in Subsection~\ref{gs:rem} bounds the absolute value of the remainder by
$0.70$ times the mean loss. The remaining $30\%$ of the loss,
together with the error in replacing $\sigma u$ by $|u|$, forces
convergence of the radial spectra even when both dimension and period vary.

\subsection{Normalization and the auxiliary field}
In the rest of this section and in Appendix~\ref{gs:check},
$\mathbb E$ denotes normalized spatial integration and $\langle\cdot,\cdot\rangle$ the
corresponding real $L^2$ pairing. All Fourier frequencies include
the factor $2\pi$. Set $\kappa=4/\pi$ and
$K_j=\kappa(-1)^{(j-1)/2}/j$ for positive odd $j$. These are the
cosine coefficients of $\sgn\cos t$.

Let $\Psi(x)$ denote the left side of \eqref{gs:root} and set
$r(s)=s/(1-e^{-s})$. Exponential decay permits termwise
differentiation on compact subintervals of $(0,\infty)$. Since
$s\Phi'(s)=\Phi(s)(2-r(s))$, we obtain
\[
 \Psi'(x)=\sum_{j\ \mathrm{odd},\,j>0}\Phi(s_j)
 \left(\frac{(2-r(s_j))^2}{s_j}-r'(s_j)\right),
 \qquad s_j=xj^2 .
\]
We have $1/2<r'<1$. The lower bound follows by writing
$r(s)=s/2+(s/2)\coth(s/2)$ and using $\sinh s>s$.
For the upper bound, note that $r(s)-s=s/(e^s-1)$ has a
negative derivative. For $1.59\le x\le1.60$ we have $\Phi(x)>0.6$ and
$1.98<r(x)<2.02$. Thus the $j=1$ term is at most
$0.6\bigl(0.02^2/1.59-0.5\bigr)$. For $j\ge3$, $s_j>14$ and
$s_j<r(s_j)<s_j+1$, so the absolute value of the summand is at
most $2s_j^2(s_j+1)e^{-s_j}$. The ratio of consecutive bounds
over odd indices is at most $(5/3)^6e^{-16\cdot1.59}<1/2$.
The absolute sum of the tail is therefore bounded by
$4\cdot14^2\cdot15e^{-14}<0.01$.
It follows that $\Psi'(x)<-0.28$ throughout $[1.59,1.60]$.
Together with the opposite signs at the endpoints verified in
Appendix~\ref{gs:check}, this proves existence and uniqueness in the interval stated in Theorem~\ref{th:gaussian}.
Fix $x=x_*$.

Multiplying the period by $\sqrt{x}$ divides each squared frequency
by $x$. In these rescaled variables the target stripe is $\sgn\cos y_1$.
The symbols $R,T,q,h$ in this section refer to scalar functions of
the squared frequency. In particular, $h(s)$ here is an auxiliary weight.
\[
 R(s)=\Phi(xs)/\Phi(x),\quad T(s)=1/R(s),\quad
 l=T'(1),\quad b=0.27,\quad q(s)=1+l(s-1)+b(s-1)^2 .
\]
Set $h(s)=(s-1)^2/(T(s)-q(s))$ for $s>0$, extending the quotient to $1$ by
continuity, and put $h(0)=0$. Its positivity off zero is verified below.
Let $\mathcal A=-\Delta$. Put $u=R(\mathcal A)\sigma$, a smooth
mean-zero function, and $Z_u=u+\Delta u$. To separate the local terms from the
multiplier term, introduce a real auxiliary field $V\in L^2$ and complete the square at each nonzero frequency. This gives
\begin{align}
 \langle\sigma,R(\mathcal A)\sigma\rangle
 &\le2\ME|u|-\langle u,T(\mathcal A)u\rangle \notag\\
 &\le\ME[2|u|-u^2+luZ_u-bZ_u^2+2VZ_u]
       +\langle V,h(\mathcal A)V\rangle .\label{gs:dual}
\end{align}
In the first pairing the zero mode of $T$ is omitted. Indeed, $T(\mathcal A)u$ agrees
with $\sigma$ away from that mode, so the pairing is finite. The
difference between the last two expressions is the sum over nonzero frequencies of
\[
 \left|\sqrt{h(s)}\,\widehat V(\xi)+
 \frac{1-s}{\sqrt{h(s)}}\widehat u(\xi)\right|^2,
 \qquad s=|\xi|^2 .
\]
The gap in the first inequality is $2\ME(|u|-\sigma u)$.

\subsection{Matching the odd harmonics}
Here $B$ and $B_j$ denote a profile and its Fourier coefficients. This notation is independent of the
earlier notation for the radius derivative. For the angular variable $t$ put $c_j=\cos jt$ and
\[
 U=\sum_j U_j c_j,\quad U_j=K_jR(j^2),\qquad
 c=\frac12\sum_j K_jU_j,\quad Z=U+U'' .
\]
For $\J=\{3,5,\ldots\}$ set
\[
 B_j=\frac{K_j-q(j^2)U_j}{j^2-1}\quad(j\in\J),\quad B_1=0,\quad
 B=\sum_j B_j c_j,\quad Y=lU-2bZ+2B .
\]
Then $h(j^2)B_j=(j^2-1)U_j$. In single sums the indices are
positive odd integers. Double sums run over $\J\times\J$.
We interpret divided differences at repeated nodes by continuity and set
\[
 n_{jk}=h[j^2,k^2],\quad m_{jk}=h(k^2)-k^2 n_{jk},
 \quad N=\sum B_j B_k n_{jk}c_j c_k,\quad
 L_{11}=\sum B_j B_k n_{jk}c'_j c'_k .
\]
For functions $f_j$ to be specified below, put $V=\sum B_j f_j$.
In each pair of modes in \eqref{gs:dual}, replace $h(s)$ by its affine
interpolant $m_{jk}+n_{jk}s$. Integration by parts then gives the spatial mean of
\begin{align}
 \mathfrak L={}&2|u|-u^2+luZ_u-bZ_u^2+2VZ_u \notag\\
 &+\sum B_jB_k(m_{jk} f_j f_k+n_{jk}\nabla f_j\cdot\nabla f_k).
 \label{gs:loc}
\end{align}
The interpolation error is the nonlocal remainder estimated in Subsection~\ref{gs:rem}.

The test profile is positive on $[0,\pi/2)$. In fact, with
$p=-U'$ and $D=p^2-UU''$, the estimates in
Appendix~\ref{gs:check} give
\begin{equation}\label{gs:profile-bounds}
 p(t)/t>0.8,\qquad D(t)>1.6,\qquad 0\le t\le\pi/2 ,
\end{equation}
using the continuous value at zero. These bounds use only the
coefficients $U_j$. Since $U(\pi/2)=0$, positivity follows by
integration. The odd frequencies also give $U(\pi-t)=-U(t)$.

On the profile $u=U$, $f_j=c_j$, $0<t<\pi/2$, write
$\mathfrak L_*=2U-W$, thereby defining $W$.
Varying the fields independently gives the Euler equations
\[
 2-2U+lZ+Y+Y''=0,\qquad
 Z+\sum_k B_k(m_{jk}+k^2 n_{jk})c_k=0.
\]
On the open quarter-period the first equation follows from the cosine series
of $\sgn\cos t$, and the second from $h(k^2)B_k=(k^2-1)U_k$.
We justify the differentiations below. We claim that
\begin{equation}\label{gs:ham}
 \mathfrak L_*-U''Y+U'Y'-2L_{11}=c .
\end{equation}
Differentiating the left side gives
\[
 U'(2-2U+lZ+Y+Y'')+
 2\sum_j B_j c'_j
 \left[Z+\sum_k B_k(m_{jk}+k^2n_{jk})c_k\right].
\]
Here both sums run over $\J$. Symmetry in $j,k$ combines
the two derivatives of each quadratic term, and $c_k''=-k^2c_k$.
The two Euler equations make this derivative vanish. The mean of
$\mathfrak L_*$ is $c$ since the squared term arising from \eqref{gs:dual} vanishes on
the stripe and interpolation is exact on the diagonal. The mean of
the remaining terms is
\[
 \sum_j j^2\{U_jY_j-h'(j^2)B_j^2\}
 =\sum_j j^2 U_j^2 T'(j^2)=0 ,
\]
where $Y_j$ is the coefficient of $Y$. Use $T=q+(s-1)^2/h$ and
\eqref{gs:root}. By symmetry, the quarter-period and full-period means agree.
Thus $W$ and $U$ both have quarter-period mean $c$.

We now justify the differentiations. The function $U$ is analytic and $B_j=O(j^{-3})$. The only slowly
decaying part of $B$ is
\begin{equation}\label{gs:B0}
 B^0=\sum_{j\in\J}\frac{K_j}{j^2-1}c_j
 =-1+\frac{\kappa}{2}t\sin t+\frac{3\kappa}{4}\cos t
 \quad(0\le t\le\pi/2).
\end{equation}
To obtain \eqref{gs:B0}, solve $-(1+\partial_t^2)B^0=1-\kappa\cos t$
on the open quarter-period with $(B^0)'(0)=0$ and subtract the
fundamental cosine mode. The series for $B^0$ and its first
derivative converge absolutely and uniformly. For $Y''$ we differentiate
the closed form in \eqref{gs:B0}, since the coefficients of $B-B^0$
decay exponentially. In particular,
\[
 (B^0)''(t)=\tfrac{\kappa}{4}\cos t-\tfrac{\kappa}{2}t\sin t,
 \qquad \lim_{t\uparrow\pi/2}(B^0)''(t)=-1 .
\]
The one-sided limit is essential here. Direct substitution of $\pi/2$ into the twice
differentiated Fourier series would give zero at the jump.

For the terms involving $n_{jk}$, \eqref{gs:smallsum} justifies
differentiating $N$ twice and $L_{11}$ once, by absolute
and uniform convergence. For the terms involving $m_{jk}$ we need only one
derivative. With $y=\min(j^2,k^2)$ and $z=\max(j^2,k^2)$,
$m_{jk}=h(y)-y h[y,z]$, so the mean value theorem gives
\[
 |m_{jk}|\le \sup_{s\ge9}|h(s)|+\sup_{s\ge9}s|h'(s)|<\infty
\]
by Appendix~\ref{gs:check}, with $y=z$ included by continuity.
Hence $\sum_{j,k}(1+j+k)|m_{jk}B_jB_k|<\infty$.
These bounds justify \eqref{gs:ham} and the identities below.

\subsection{The local quadratic loss}
We now choose the fields so that the local expression agrees with the stripe value up to a divergence and a quadratic loss. For the remainder of this section $p(t)$ denotes the negative derivative
of $U$ as in \eqref{gs:profile-bounds}. All averages are on the normalized torus.
At points where $u>0$, $r=|\nabla u|>0$, set
\[
 (u,r)=\rho(U(t),p(t)),\quad f_j=\rho c_j(t),\quad V=\rho B(t).
\]
The amplitude and angle are uniquely determined since $(p/U)'=D/U^2$. Extend $f_j,V$
oddly in $u$. Write $e=\nabla u/r$ where the function is positive. Relative to this direction, denote the
transverse block of the Hessian by $H_\perp$, its trace by $v$ and
the mixed column by $w$. Put
\[
 a=\rho-1,\qquad \eta=\Delta u-\rho U'',\qquad X=(\eta-v)e+w .
\]
Then $Z_u=\rho Z+\eta$. In the frame with first direction $e$,
\[
 \nabla\rho=(p/D)X,\quad \nabla t=-e+\frac{U}{\rho D}X,\qquad
 \nabla f_j=-\rho c'_j e+\alpha_j X,\quad
 \alpha_j=(p c_j+U c'_j)/D .
\]
Collecting the gradient terms in \eqref{gs:loc} gives
$\rho^2 L_{11}+\rho M(\eta-v)+J|X|^2$, where
\[
 M=(-pN'-2U L_{11})/D,\qquad
 J=\sum B_jB_k n_{jk}\alpha_j\alpha_k .
\]

To choose the first flux, consider a constant multiple $\rho$ of the stripe profile and set $\eta=v=0$, $w=0$ and $H_\perp=0$.
We want the divergence of $F\nabla u$ to change
$2\rho U-\rho^2W$ into $c-c(\rho-1)^2$. Matching the coefficients of
$\rho$ and $\rho^2$ determines the two terms in $F$ below.
At unit amplitude the profile identities then cancel the term linear
in $\eta$. The second flux vanishes on the stripe and cancels the
remaining term linear in the transverse trace $v$.

Define $F=F_0+\rho F_1$, $F_*=F_0+F_1$ and $G$ by
\begin{align}
 U'F_0=2\int_0^t(c-U),\quad U'F_1=\int_0^t(W-c),\quad
 U'^2G=\int_0^t m,\quad m=-U'(F_*+Y).\label{gs:fields}
\end{align}
Here $m$ without subscripts is scalar. We have
\begin{equation}\label{gs:aux}
 m'=-2U'Y'+2L_{11},\qquad
 U'(F_*+F_1)=-U'Y+UY'-N'.
\end{equation}
The first identity follows from \eqref{gs:ham}. For the second, differentiate
the right-hand side. The second Euler equation yields
\[
 N''=2L_{11}+2BZ+2\sum_{j,k}m_{jk}B_jB_kc_jc_k .
\]
Combining this with the first Euler equation gives $2(W-U)$.
The integration constants vanish at zero. In particular $G=O(t^2)$
and both $F_i$ vanish at $\pi/2$.

The next step is to cancel the linear terms without changing the spatial mean. To do so, add to \eqref{gs:loc} the divergence of
\[
 F\nabla u+G((\Delta u)I-\nabla^2u)\nabla u
\]
with $F$ odd and $G$ even in $u$. Set
\[
 S=-UU'F_0'/D,\quad A=F_0+S,\quad C=G-UU'G'/D,\quad P=C+G .
\]
After collecting terms, the resulting expression is $c-\loss$, where
\begin{align}
 \loss={}&ca^2+aA\eta+b\eta^2-aSv-P\eta v+Cv^2
       +P|w|^2+G|H_\perp|^2-J|X|^2 .\label{gs:loss}
\end{align}
To verify this identity, consider the two fluxes separately. The divergence of the first is
$r^2 F_u+F\Delta u+rF_r(\rho U''+\eta-v)$.
At $\eta=v=0$ it is $\rho(U'F_0)'+\rho^2(U'F_1)'$,
which gives $c-ca^2$ together with $2\rho U-\rho^2W$.
Since $r\partial_r=(\rho p^2\partial_\rho-UU'\partial_t)/D$,
the coefficient of $\eta$ before the second divergence is
$F+rF_r+\rho(Y+M)$. This is affine in $\rho$ with intercept $A$.
At $\rho=1$ its product with $D$ is
\[
 U'^2(F_*+F_1)-U(c-\mathfrak L_*)+DY+U'N'-2U L_{11}=0
\]
by \eqref{gs:ham} and \eqref{gs:aux}. Thus the coefficient is $-aA$.
The divergence of the second flux is
\[
 G((\Delta u)^2-|\nabla^2u|^2)+r^2G_u v+
 rG_r((\rho U''+\eta-v)v-|w|^2).
\]
Its linear term in $v$ is $\rho (U'^2G)'v/U'=-\rho(F_*+Y)v$.
Together with $-rF_rv-\rho Mv$ this yields $aSv$.
The remaining quadratic terms give \eqref{gs:loss}.

To integrate this identity on the torus, we must check that the fluxes introduce no singular terms where the coordinate frame degenerates.
At $r=0$ with $u\ne0$ put $t=0$, $\rho=|u|/U(0)$ and
$\eta=\sgn(u)\Delta u-\rho U''(0)$, using reflection for $u<0$.
Near this set, $p'(0)>0$ and $r/|u|=p(t)/U(t)$ give $t=O(r)$
locally. Since $U'(0)=0$ and $F_i',G'=O(t)$ by \eqref{gs:fields}
and \eqref{gs:aux}, the radial derivatives of $\rho,F_i,G$ vanish
at $r=0$. The flux therefore extends differentiably there.
Moreover $S,C,P,G$ vanish at $t=0$, and $J=O(t^2)$ by
Appendix~\ref{gs:check}. Thus \eqref{gs:loss} reduces to
\[
 \loss=ca^2+aF_0(0)\eta+b\eta^2,
\]
which is independent of the choice of the first axis.

At $u=0$, $r>0$, the angle is $\pi/2$. Both $F_i$ vanish there,
so their odd extensions are locally Lipschitz across this interface,
as is the even extension of $G$. At a common zero of $u$ and $\nabla u$
we extend the flux by zero. It is the regularity of the full flux that matters here. The angular factor $G$ itself need not
have a limit there.

To justify this extension, let $z=(u,\xi)$ with $\xi=\nabla u$.
For a bounded Lipschitz map $\omega$ on the unit sphere, put
$\mathcal T(z)=|z|\omega(z/|z|)$ for $z\ne0$ and $\mathcal T(0)=0$. Then
\[
 |\mathcal T(z)-\mathcal T(z')|\le
 (\|\omega\|_\infty+2\,\mathrm{Lip}(\omega))\,|z-z'|.
\]
For nonzero $z,z'$ the triangle inequality gives
\[
 |z'|\left|\frac{z}{|z|}-\frac{z'}{|z'|}\right|
 \le \bigl||z'|-|z|\bigr|+|z-z'|.
\]
To compare the values of the extension, add and subtract $|z'|\omega(z/|z|)$ and use the reverse triangle
inequality. The estimate at zero follows from boundedness.

On the unit sphere the angle $t$ depends Lipschitz continuously on
$(|u|,|\xi|)$. Indeed, the polar angle of $(U(t),p(t))$ has derivative
$D/(U^2+p^2)$, bounded away from zero by \eqref{gs:profile-bounds},
and $\rho=|z|/(U^2+p^2)^{1/2}$. Thus $F_0\xi$, $G\xi$ and $f_j$
are degree-one extensions of Lipschitz maps on the sphere, with
the prescribed reflections. For $f_j$ use $c_j(\pi/2)=0$.
The term $\rho F_1\xi$ has one additional factor $|z|$ and hence
is locally Lipschitz as well. Since $u$ is smooth, multiplication
of $G\xi$ by $(\Delta u)I-\nabla^2u$ preserves local Lipschitz
continuity. Thus both fluxes have the
required regularity, and we obtain $f_j\in H^1$.

On $u<0$ we compute the error variables using $-u$. Both fluxes
are unchanged under this reflection. On $\{u=0\}$ the gradient
vanishes almost everywhere by the level-set property for weak
derivatives. Applying the same property to each component of the gradient
shows that the Hessian also vanishes almost everywhere there. The field and its weak derivative also
vanish almost everywhere on that set. At joint zeros put $\rho=0$,
$\eta=0$ and $\loss=c$. The other zeros of $u$ form a null
set. The integral of a weak divergence on the torus is zero. We therefore obtain
\begin{equation}\label{gs:local-integral}
 \ME\mathfrak L=c-\ME\loss .
\end{equation}

\subsection{Control of the nonlocal remainder}\label{gs:rem}
We now estimate the cost of replacing the multiplier by its affine interpolants. Each interpolation error contains two factors, one for each harmonic. We express each factor acting on its field as a scalar term plus a divergence. This allows us to estimate the integrated error in terms of the local loss.
Define $\beta_j=(p\sin jt+Uj\cos jt)/D$,
$\gamma_j=(\sin jt)/p-\beta_j$ and
\[
 d_j=\frac{B_j}{j}(\beta_j\eta+\gamma_j v),\qquad
 E_j=\frac{B_j}{j^2}\alpha_j X .
\]
At $t=0$ use the limiting values $\sin(jt)/p(t)=j/p'(0)$ and $\alpha_j=\gamma_j=0$.
Then $\beta_j=j/p'(0)$, so the residuals do not depend on the choice of frame. Set $d_j=E_j=0$ at a joint
zero of $u$ and $\nabla u$. Extend the residuals oddly in $u$. To identify
the equation they
satisfy, set $p_j=\rho\sin(jt)e$ on the positive side and extend it oddly under $u\mapsto-u$.
Then
\[
 \nabla f_j=jp_j+\alpha_jX,\quad
 \operatorname{div}p_j=-j f_j+\beta_j\eta+\gamma_jv,\qquad
 \frac{B_j}{j^2}(\mathcal A-j^2)f_j=-d_j-\operatorname{div}E_j .
\]
The field $p_j$ is locally Lipschitz across $r=0$ since
$\sin(jt)/p(t)$ has a smooth even extension at zero. On either side of
$u=0$ one can write $p_j=(\sin(jt)/p(t))\nabla u$, using the angle
of $(|u|,r)$. The two traces therefore agree when $u=0$ and $r>0$.
For fixed $j$ the extended ratio $\sin(jt)/p(t)$ is Lipschitz on
$[0,\pi/2]$. The estimate for homogeneous extensions thus applies to
$p_j$ as a function of $(u,\nabla u)$, with value zero at joint
zeros. Its weak derivative vanishes almost everywhere on that set.
Consequently, the residual identity holds in $H^{-1}$ without an
additional measure on the interface. The following estimates, proved in Appendix~\ref{gs:check}, use normalized volume.
\begin{lemma}\label{gs:lem}
There is an absolute constant $\varepsilon>0$ such that
$\loss\ge\varepsilon(a^2+\eta^2)$.
With $L=(\ME\loss)^{1/2}$ we have
\begin{align}
 \gnorm{\sum d_j}&\le 0.110L,& \gnorm{\sum E_j}&\le 0.064L,\notag\\
 \sum j^{-2}\gnorm{d_j}&\le 0.018L,&
 \sum j^{-2}\gnorm{E_j}&\le 0.010L.\label{gs:cost}
\end{align}
For $s\ge0$ and odd squares $y,z\ge9$ define
\[
 D_y(s)=\frac{sh(s)-yh(y)}{y-s}\quad(s\ne y),\qquad
 D_y(y)=-h(y)-yh'(y),\qquad F_{yz}(s)=[s,y,z](t^2h(t)).
\]
The value at $s=y$ is the continuous extension. For each multiplier $m$, the three entries below bound
$|m|$, $\sqrt{s}|m|$ and $s|m|$, respectively.
\begin{align}
 h&\quad (5,8,11),&
 yD_y&\quad (18,33,60),&
 yz F_{yz}&\quad (120,246,500).\label{gs:mult}
\end{align}
\end{lemma}

For each pair of harmonics the interpolation remainder is
$(s-j^2)(s-k^2)h[s,j^2,k^2]$. To separate the dependence on the two interpolation nodes, we use the identity
\begin{equation}\label{gs:split}
 yz\,h[s,y,z]=h(s)+D_y(s)+D_z(s)+F_{yz}(s).
\end{equation}
For distinct nodes this follows by collecting the coefficients of
the three values of $h$. Continuity covers repeated nodes. First truncate the sums
in the interpolation identity. By the residual identity, the integrated error is a sum of Fourier pairings of
$d_j+\operatorname{div} E_j$ with $d_k+\operatorname{div} E_k$,
with the multiplier on the right of \eqref{gs:split} evaluated
at $s=|\xi|^2$, $y=j^2$, $z=k^2$. By the Cauchy--Schwarz inequality in Fourier
space, a multiplier satisfying the three bounds $(a_0,a_1,a_2)$ in \eqref{gs:mult} gives a continuous
pairing on $H^{-1}\times H^{-1}$ of absolute value at most
\[
 a_0 \delta_1\delta_2+a_1(\delta_1\varepsilon_2+\varepsilon_1\delta_2)+a_2 \varepsilon_1\varepsilon_2,
\]
where $\delta_i$ and $\varepsilon_i$ denote the $L^2$ norms of the scalar and vector
components of the $i$th residual, respectively.
For each fixed smooth input, $\alpha_j,\beta_j,\gamma_j=O(j)$
uniformly in $t$ by \eqref{gs:profile-bounds} and $|\sin jt|\le jt$.
Hence
\[
 |d_j|\lesssim j^{-3}(|\eta|+|v|),\qquad
 |E_j|\lesssim j^{-4}|X| .
\]
Both series converge absolutely in $L^2$. The local terms converge
by \eqref{gs:smallsum}, the formula for $m_{jk}$ and
$\|\nabla f_j\|_2=O_u(j)$. We can now remove the truncation and apply \eqref{gs:cost}.
For the $h(s)$ term we sum over both indices before taking norms,
since $h(s)$ depends on neither index. For each $D$ term we can
first sum over the free index. The last term uses both weighted sums.

Set $(d,e,f,g)=(0.110,0.064,0.018,0.010)$, the four constants in
\eqref{gs:cost}. For $L>0$, the absolute error divided by $L^2$ is at most
\begin{align*}
 &5d^2+16de+11e^2+2\bigl(18df+33(dg+ef)+60eg\bigr)\\
 &\qquad{}+120f^2+492fg+500g^2=0.692348<0.70.
\end{align*}
When $L=0$, all four bounds in \eqref{gs:cost} vanish, so the
remainder is zero. Thus in all cases the absolute remainder is at most
$70\%$ of the mean loss.
Together with \eqref{gs:dual} and \eqref{gs:local-integral}
this proves
\begin{equation}\label{gs:strict}
 \langle\sigma,R(\mathcal A)\sigma\rangle
 +2\ME(|u|-\sigma u)+0.30\ME\loss\le c .
\end{equation}
The Fourier series of the stripe shows that it attains the energy bound.
Multiplying by $\Phi(x)$ proves the value in Theorem~\ref{th:gaussian}.

\subsection{Radial rigidity}
\begin{proof}[Completion of the proof of Theorem~\ref{th:gaussian}]
Consider a maximizing sequence in the rescaled variables and write
$u=R(\mathcal A)\sigma$ for the corresponding functions, suppressing the sequence index. By \eqref{gs:strict}
we have $\rho\to1$ in $L^2$, $\eta\to0$ in $L^2$, and
$\ME(|u|-\sigma u)\to0$. Let $\theta=t$ on the positive side and
$\theta=\pi-t$ on the negative side. Then $u=\rho U(\theta)$ and
$|\nabla u|=\rho p(\theta)$, extending $p=-U'$ to $[0,\pi]$.
At $u=0$ take $\theta=\pi/2$. On the negative side the reflected
error satisfies $\Delta u-\rho U''(\theta)=-\eta$.
The amplitude and Laplacian estimates thus give
\[
 \gnorm{\Delta u-U''(\theta)}\to0,\qquad
 \ME\big||\nabla u|^2-p(\theta)^2\big|\to0 .
\]
For each integer $j\ge1$ choose a bounded $C^2$ function $\psi_j$
with bounded derivatives such that $\psi_j(U(t))=\cos jt$ on
$[0,\pi]$. Strict monotonicity and the nonvanishing derivative give the required function in the interior. At each endpoint the even
analytic expansion has a nonzero quadratic term, so the function extends smoothly there.
The chain rule gives
\[
 \ME|(\Delta+j^2)\psi_j(u)|\to0 .
\]
Indeed, $u-U(\theta)\to0$ in probability and both derivatives can
be taken uniformly continuous by a compactly supported extension.
Substitute the preceding approximations for the Laplacian and
the squared gradient and use the scalar identity differentiated twice. The Laplacian integrates to zero on the torus. Hence all
nonconstant cosine moments of $\theta$ tend to zero. The density
of polynomials in $\cos\theta$ implies that the angular laws converge
weakly to the uniform law on $[0,\pi]$. For $\delta>0$,
\[
 \gnorm{\sigma-\sgn\cos\theta}^2\le
 4\ME\mathbf1_{\{|u|\le\delta\}}+
 (2/\delta)\ME(|u|-\sigma u).
\]
The limiting law of $u$ has no atom at zero. Taking the limit superior along the sequence
and then letting $\delta\downarrow0$ proves convergence in $L^2$.

To recover the radial spectrum from the angular law, we pass to the heat semigroup. For each $r>0$, heat contraction in $L^1$ and Duhamel's formula give
\[
 \ME|e^{-r\mathcal A}\psi_j(u)-e^{-rj^2}\psi_j(u)|
 \le r\ME|(\Delta+j^2)\psi_j(u)| .
\]
Approximate $\sgn\cos\theta$ by its finite cosine sums with $\cos j\theta$
replaced by $\psi_j(u)$. For each fixed truncation degree the limiting squared error
equals the squared error in $L^2([0,\pi],d\theta/\pi)$ by weak convergence of the angular laws.
Indeed, $\|\psi_j(u)-\cos(j\theta)\|_2\to0$ for each fixed $j$
by the Lipschitz bound and $\|\rho-1\|_2\to0$. The only discontinuity
of the sign on this arc has zero mass under the limiting law.
In particular $\ME[\sigma\psi_j(u)]\to K_j/2$ for odd $j$.
Apply the heat estimate and pair with the
bounded sign. Removing the degree cutoff by $L^2$ contraction yields
\[
 \int e^{-rs}\,d\nu_\sigma(s)\longrightarrow
 \tfrac12\sum_j K_j^2 e^{-rj^2}.
\]
The measures have mass one. The density of polynomials in $e^{-s}$ gives weak
convergence on $[0,\infty]$. Undoing the rescaling gives $\nu_*$.
\end{proof}

\section{The first correction and the dimension gaps}\label{sec:geometry}
Write $a_n=\V_K^2$ for the unit ball $K$ in $\R^n$. Since the period is free, rescaling
all frequencies by the same positive
factor leaves the variational supremum unchanged. For this section let
\[
 M_n(t)=\av_{K}\exp(it\sqrt{n+2}\,x_1)\dd x,\qquad
 Q_n(s)=\frac{|tM_n'(t)|^2}{1-M_n(t)^2},\quad t=\sqrt s>0,
 \qquad Q_n(0)=0 .
\]
Thus $a_n$ is the supremum of the sign energies with weight $Q_n(|\xi|^2)$.
Stam \cite{Stam} proved that normalized ball marginals converge
in total variation to a Gaussian law. Expanding $Q_n$ requires additional control of the derivative
and of the denominator near zero. We use $\Phi$ and $P_1$
from \eqref{eq:gauss-weights}.
\subsection{Uniform expansion of the radial weight}
\begin{lemma}\label{lem:expansion}
There is a smooth function $D$ on $[0,\infty)$ such that, as $n\to\infty$, uniformly in $s\ge0$,
\begin{equation}\label{eq:radial-exp}
 Q_n(s)=\Phi(s)+n^{-1}P(s)+n^{-2}D(s)+O(n^{-3}),\qquad P=P_1.
\end{equation}
The three coefficient functions extend smoothly through zero and
all their derivatives decay exponentially at infinity.
\end{lemma}
\begin{proof}
The coordinate density is proportional to
\[
 f(u,x)=\left(1-\frac{ux^2}{1+2u}\right)_+^{(1-u)/(2u)},
 \qquad u=1/n,\qquad f(0,x)=e^{-x^2/2}.
\]
We justify a second-order Taylor expansion with $O(u^3)$
remainder in the norm
$\int (1+x^2)|f|\dd x+\int|\partial_x(xf)|\dd x$.
For $0<u\le1/40$ and $v=ux^2/(1+2u)\le1/2$ use
\[
 \log f=-\frac{(1-u)x^2}{2(1+2u)}
                \int_0^1(1-rv)^{-1}\dd r .
\]
The derivatives through order three in $u$, even after one $x$ derivative,
are polynomially bounded for $\log f$, and $f\le e^{-x^2/4}$.
On $1/2<v<1$ we have $u^{-1}\le2x^2$. Differentiating the original
power gives a polynomial bound in $1+|x|$ times
$(1+|\log(1-v)|^4)(1-v)^{(1-u)/(2u)-4}$.
Half of the original exponent absorbs the logarithmic factors and the loss of four powers,
and the remaining half gives $e^{-x^2/8}$. At the moving boundary
these derivatives extend by zero. We thus obtain integrable majorants
for Taylor's formula, including the mixed derivatives.
Normalization by the integral preserves this expansion. The coefficients
are even polynomials times the Gaussian density $\gamma$. The first two are
\[
 \gamma(x),\qquad -\tfrac14(x^4-6x^2+3)\gamma(x).
\]
Indeed, the first variation before normalization is
$(3x^2/2-x^4/4)e^{-x^2/2}$.

Fourier transformation gives, with $s=t^2$ and a polynomial $P_2$,
\[
 M_n(t)=e^{-s/2}\left(1-\frac{s^2}{4n}+\frac{P_2(s)}{n^2}\right)
           +O(n^{-3}\min(s,1)).
\]
The same error bound holds for the expansion of $tM_n'(t)$ obtained
by applying $t\partial_t$ to the explicit terms.
For $|t|\le1$ use the evenness of the remainder, its
zero mass and its second absolute moment. For $|t|>1$ integrate by parts using the derivative of
$x$ times the remainder. Since $P_2(0)=0$, both $1-M_n^2$ and $tM_n'$
admit these expansions with every coefficient $O(\min(s,1))$.
For $s>0$ put $w=\min(s,1)$ and write
\[
 Q_n(s)=w\,\frac{(tM_n'(t)/w)^2}{(1-M_n(t)^2)/w}.
\]
Unit variance gives $M_n(t)=1-s/2+O(s^2)$ near zero. Thus the
normalized denominator tends to one there. Its leading term
$(1-e^{-s})/w$ is bounded away from zero on $(0,\infty)$, so the
uniform expansion permits division for all sufficiently large $n$.
At zero the prefactor $w$ ensures that the expression vanishes by continuity.
The first variation of $tM_n'$ is $-se^{-s/2}(s-s^2/4)$, giving
the stated $P$. The second coefficient is a sum of products of
Gaussian polynomials divided by powers of $1-e^{-s}$, with removable
singularities at zero by the preceding vanishing orders.
This proves the lemma.
\end{proof}

\subsection{The first dimension correction}
\begin{proof}[Proof of Theorem~\ref{th:correction}]
We use the frequency scale of $Q_n$ throughout this proof.
The stripe in Theorem~\ref{th:gaussian} has radial law $\nu_*$ at this scale, so
\[
 a_n\ge\int Q_n\,d\nu_*=\G+n^{-1}\int P_1\,d\nu_*+O(n^{-2}).
\]
Choose a periodic sign $\sigma_n$ in dimension $n$ with
$\int Q_n\,d\nu_{\sigma_n}\ge a_n-n^{-3}$.
Since $\|Q_n-\Phi\|_\infty=O(n^{-1})$,
\[
 \G-O(n^{-1})\le\int\Phi\,d\nu_{\sigma_n}\le\G .
\]
Theorem~\ref{th:gaussian} gives $\nu_{\sigma_n}\rightharpoonup\nu_*$.
Discarding the nonpositive term $n(\int\Phi\,d\nu_{\sigma_n}-\G)$
in the upper estimate yields
\[
 \int P_1\,d\nu_*-O(n^{-1})
 \le n(a_n-\G)\le\int P_1\,d\nu_{\sigma_n}+O(n^{-1}).
\]
The two bounds have the same limit because $P_1$ is continuous on
$[0,\infty]$. Integrating against \eqref{eq:stripe-limit} gives
\eqref{eq:an-correction}. The numerical enclosure is checked in
Appendix~\ref{gs:check}.
\end{proof}

\subsection{Transport of periodic signs}
Fix any \(d\), period \(L\) and measurable sign \(\sigma\) on
\(\T_L^d\). For every real \(n\times d\) matrix \(A_0\),
\begin{equation}\label{eq:pullback}
 \V_K^2\ge\sum_{j\in\Z^d}\Gamma_K(A_0 u_j)
                   |\widehat\sigma(j)|^2,\qquad u_j=2\pi j/L .
\end{equation}
For a rational matrix with common denominator \(q\), test on
\(\T_{qL}^n\) with \(\sigma(A_0^\top x+z)\), averaging over
\(z\in\T_L^d\). For each index in the output lattice \(l\), the Fourier
coefficient in \(z\) at \(j\) of the spatial coefficient at \(l\)
is \(\widehat\sigma(j)\mathbf1_{\{l=qA_0j\}}\) by Fubini.
Thus Parseval's identity in \(z\) proves the claim even for a noninjective
matrix. Approximate real matrices by rational ones and apply
Fatou's lemma. Assigning the value zero at the origin makes \(\Gamma_K\) lower
semicontinuous there.

Here and below one may equivalently use $Q_n(|A_0u_j|^2)$ in
\eqref{eq:pullback} by scaling $A_0$.

\subsection{Projection onto a random hyperplane}
Choose a uniformly rotated orthogonal projection from $\R^{n+1}$ to
$\R^n$, identifying the hyperplane isometrically with $\R^n$,
and multiply it by $\sqrt{(n+1)/n}$. For a fixed frequency of squared
length $s$, its new squared length has the distribution $sZ$, where
\[
 Z=\frac{n+1}{n}(1-U),\qquad U\sim{\rm Beta}(1/2,n/2).
\]
Indeed, $U$ is the square of a coordinate of a uniform point on the
unit sphere, as follows by normalizing a standard Gaussian vector.
The beta moments $\mathbb E U^j=\prod_{i=0}^{j-1}(1+2i)/(n+1+2i)$ give
\[
 \mathbb EZ=1,\quad \mathbb E(Z-1)^2=\frac{2}{n(n+3)},\quad
 \mathbb E|Z-1|^3=O(n^{-3}).
\]
For each coefficient function $f$ in Lemma~\ref{lem:expansion},
a Taylor expansion at $Z=1$ gives, uniformly in $s$,
\[
 \mathbb E f(sZ)=f(s)+\frac{s^2 f''(s)}{n(n+3)}+O(n^{-3}).
\]
On $Z\ge1/2$ use the boundedness of $s^3f'''(sZ)$, and on $Z<1/2$
bound the function and its Taylor polynomial separately and use the
third absolute moment. Thus
\begin{equation}\label{eq:projection}
 \mathbb E Q_n(sZ)-Q_{n+1}(s)=n^{-2}H(s)+O(n^{-3}),\qquad
 H(s)=P(s)+s^2\Phi''(s).
\end{equation}
The cancellation of $D$ is essential here.

In fact, $H(s)>0$ for every $s>0$. Put $r=s/(1-e^{-s})$. Direct
differentiation gives
\[
 H(s)/\Phi(s)=2(r-1)^2+s(2-3r/2).
\]
The right side is increasing in $r$ for $r\ge1+s/2$, and
$r>1+s/2$ by $\tanh(s/2)<s/2$. For $0<s\le2$ substitution
of $1+s/2$ gives $s(2-s)/4$. For $s\ge2$ use $r>s\ge1+s/2$ to get $(s-2)^2/2$. Both comparisons are strict.

\subsection{Successive dimensions}
\begin{proof}[Proof of Theorem~\ref{th:geometry}]
For a bounded Borel weight $q$ on $[0,\infty)$ let $S_n(q)$ be the
supremum of $\int q\,d\nu_\sigma$ over all periods and all signs
in dimension $n$. We use the pointwise supremum
norm on the weights because $\nu_\sigma$ is atomic. Parseval's identity and extension by constancy
in the last coordinate give
\[
 |S_n(q)-S_n(\widetilde q)|\le\|q-\widetilde q\|_\infty,
 \qquad S_n(q)\le S_{n+1}(q).
\]
In particular, $a_n=S_n(Q_n)$ and $\mathcal G_n=S_n(\Phi)$.
By \eqref{eq:radial-exp},
\[
 |a_n-\mathcal G_n|\le\|Q_n-\Phi\|_\infty=O(n^{-1}),\qquad
 a_n-a_{n+1}\le\|Q_n-Q_{n+1}\|_\infty=O(n^{-2}).
\]
Thus $a_n\to\G$ since $(\mathcal G_n)$ is nondecreasing with supremum $\G$.
These estimates are independent of the description of Gaussian extremizers.

Appendix~\ref{sec:finitegap} proves \eqref{eq:disk-gap} and the
adjacent lower bound in \eqref{eq:adj} for $1\le n\le12$. For $n\ge13$,
average \eqref{eq:pullback} over the scaled projections and use
\eqref{eq:bridge}. Since $\nu_\sigma$ is a probability measure,
taking the supremum over signs in dimension $n+1$ gives
\[
 a_n\ge\left(1+\frac{3}{1000n^2}\right)a_{n+1}
       -\frac{1}{1000n^2}.
\]
The test at the start of Appendix~\ref{sec:explicitgap} gives
$a_{n+1}>0.36$, whence $a_n-a_{n+1}>1/(12500n^2)$.
Increasing the constant in the upper
bound covers the finitely many remaining dimensions. Summing the adjacent bounds and using
$1/n\le\sum_{k\ge n}k^{-2}\le2/n$ proves \eqref{eq:adj}.
\end{proof}

Radial rigidity gives a further asymptotic lower
bound expressed in terms of the stripe. Choose signs $\sigma_{n+1}$ whose
$Q_{n+1}$ energies are within $n^{-3}$ of $a_{n+1}$. As in the
proof of Theorem~\ref{th:correction}, their radial laws converge
to $\nu_*$. Averaging \eqref{eq:pullback} and applying
\eqref{eq:projection} yields
\[
 n^2(a_n-a_{n+1})\ge\int H\,d\nu_{\sigma_{n+1}}-O(n^{-1}).
\]
Since $H$ is continuous on $[0,\infty]$ and positive at every atom
of $\nu_*$, we obtain
\[
 \liminf_{n\to\infty} n^2(a_n-a_{n+1})\ge\int H\,d\nu_*>0.
\]

\section{Reversal of the dimension comparison}\label{sec:reverse}
\begin{proof}[Proof of Corollary~\ref{cor:cross}]
Write $F_d$ for the profile of the ball in dimension $d$.
For each pair of dimensions in the corollary, $a_d>a_N$ by
Theorem~\ref{th:geometry}. Since $F_d(0)=d<N=F_N(0)$ whereas
$\lambda(F_d-F_N)(\lambda)\to(a_d-a_N)/8>0$, there exist
$0<\alpha<\beta<\infty$ such that the profile difference is negative at the first point and positive at the second.
We can choose the constants so that the comparisons hold uniformly on $[0,\alpha]$ and
$[\beta,\infty)$, respectively. This follows from continuity at zero and the fact that the ratio $F_d/F_N$ tends to
$a_d/a_N>1$ at infinity. Apply Theorem~\ref{th:profile} for the
two fixed dimensions. For fixed $h$ the norm is continuous in
$1<p<\infty$ by log-convexity in $1/p$. Indeed, apply H\"older's inequality
inside each average to the factorization
$|f|=(|f|^{p/p_0})^{1-\theta}(|f|^{p/p_1})^\theta$ for
$1/p=(1-\theta)/p_0+\theta/p_1$, then again to the outputs.
The intermediate value theorem gives a crossing. For any sequence
of crossings as $h\downarrow0$, the scaled parameters $(p-1)/h$
lie in $[\alpha,\beta]$ for all sufficiently small $h$. By the
uniform relative asymptotics, every limit point solves
$F_d(\lambda)=F_N(\lambda)$.

Finally, fix $p>1$ and compare $d=1$ with any $N\ge2$.
The full-radius norms are $p/(p-1)$ in dimension one and strictly
larger in dimension $N$ by \cite[Corollary~1.3 and Proposition~1.5]{CHMNW}.
The truncated norms increase to these full norms as $h\to\infty$.
To see this, rescale the interval of radii to $[(1+h)^{-1/2},(1+h)^{1/2}]$ and use
monotone convergence on every input. For continuity in $h>0$, let $[a,b]$ be the interval of radii
added when the window expands. By \eqref{eq:path}, the increase in
the maximum is bounded by $\int_a^b |B_r(|f|)|\dd r$. Its $L^p$ norm
is therefore at most $2n\log(b/a)\norm f_p$. This gives the asserted change of order in $h$.
\end{proof}
The argument leaves open both the uniqueness of the crossing and the
existence of a common radius threshold for all pairs of dimensions.

\appendix
\renewcommand{\thesection}{\Alph{section}}
\makeatletter
\def\appheading@section{Appendix~}
\renewcommand{\@seccntformat}[1]{\csname appheading@#1\endcsname
  \csname the#1\endcsname.\hskip 0.5em}
\makeatother
\section{Finite bounds for the Gaussian sign problem}\label{gs:check}
We verify Lemma~\ref{gs:lem}, the profile
bounds \eqref{gs:profile-bounds} and the intervals in
Theorems~\ref{th:gaussian} and~\ref{th:correction}. We retain
the notation of Section~\ref{sec:gauss}.
The angular test uses only the interval enclosing the root,
so it requires no rounding of the maximizing scale.

\subsection{Scale and energy}
The scripts \texttt{verify.py} and \texttt{spectral.py} use integer
intervals with outward rounding, following the enclosure principle of
interval arithmetic \cite{MKC}. They require Python 3 with assertions
enabled. The printed approximations are for reference.
All comparisons use integer arithmetic. In \texttt{verify.py} the grid unit is $10^{-24}$.
The scalar frequency calculation in \texttt{spectral.py} resets it to
$10^{-66}$ and reconstructs the input intervals. To enclose $e^t$ for
$0\le t\le60$, evaluate the Taylor polynomial of degree $64$
at $t/64$. Add $[0,2]$ grid units for the tail and raise the resulting
enclosure to the power $64$. The adjacent multiples of $10^{-20}$ used for
$\pi$ follow from $16\arctan(1/5)-4\arctan(1/239)$ by the alternating
series. For \eqref{gs:root} and the stated values, the terms
through $j=5$ suffice. For $j\ge7$ use
$(e^{xj^2}-1)^{-1}\le2e^{-1.59j^2}$ and a geometric sum starting at
seven. The tails in \eqref{gs:root}, $c$ and the correction are bounded
respectively by $10^{-22},4\cdot10^{-24},10^{-20}$.

At the lower and upper endpoints, the
left side of \eqref{gs:root} lies, respectively, in
$[4.5836,4.5838]\cdot10^{-14}$ and
$[-2.2902,-2.2900]\cdot10^{-15}$.
For \eqref{eq:stripe-value} use $\Phi(x)c$ and for the correction
use the series in \eqref{eq:an-correction} with the same enclosure of
$x$. We interpret every terminating decimal input as an exact rational number. The auxiliary bounds
for $\Psi'$ in Section~6.1 are checked in \texttt{stationarity.py}.
For $0\le t\le26$ the Taylor polynomial of degree 128 for $e^t$ at
zero has error at most $2t^{129}/129!$ by geometric summation.

\subsection{Frequency bounds}
Write $d=e^x-1$. For $0\le s\le4$ use $h=s/P_0(s)$ with coefficients
\[
 [s^i]P_0=\sum_{m\ge i+3}\frac{(m-i-2)x^m}{m!d}
             -l\mathbf1_{i=0}-b\mathbf1_{i=1}.
\]
This follows by dividing $(e^{xs}-1)/d-s^2q(s)$ by $s(s-1)^2$
using the double zero at one. Keep $0\le i<108$, $m<130$.
The truncation error in each retained coefficient is below $10^{-66}$
and the remaining series tail on this interval is below $10^{-56}$
by the factorial series. For larger $s$ use
\[
 h=\frac{d\,s^2(s-1)^2 e^{-xs}}{1-(1+ds^2 q(s))e^{-xs}} .
\]
The code verifies positivity of the denominators, $0<h(9)<0.0125$
and $|h'(9)|<0.014$. Beyond 25 the last denominator exceeds $0.99$.
For $s\ge25$ the product rule gives
\[
 |h^{(i)}(s)|\le40s^4 e^{-1.59s}\quad(0\le i\le2).
\]
Indeed, $1+ds^2q(s)$ and its first two derivatives are bounded by
$6s^4$, so the reciprocal denominator and its first two derivatives
are bounded respectively by $1.01,10^{-8},10^{-8}$ there.
These estimates also bound $f=s^2h$ and its first two derivatives
by $50s^6 e^{-1.59s}$.

The scalar test uses cells of length $0.001$ on $[0,25]$.
First suppose $0\le s\le8.5$. At $y=z=9$ we use the defining
formulas for $D_9$ and $81f[s,9,9]$. For $y\ge25$ we bound $|yD_y|$
by $25(sh(s)+0.0001)/(25-s)$. In the mixed case we may take
$y=9$ and $z\ge25$ by symmetry. Then
\[
 |9z f[s,9,z]|\le \frac{225}{25-s} (|f[s,9]|+0.07).
\]
The bounds at $9$ and on $[25,\infty)$ give $|f[9,z]|<0.07$.
For $y,z\ge25$ use
\[
 |yz f[s,y,z]|\le\left(\frac{25}{25-s}\right)^2(f(s)+0.0001).
\]
Indeed, $|f(y)+(s-y)f[y,z]|<0.0001$ by ordering $y\le z$ and
using the decreasing derivative bound. In the mixed case the
script adds the symmetric error $[-0.07,0.07]$ before taking
absolute values.

Now suppose $s\ge8.5$ and set $g(u)=u f(1/u)$. Replacing the nodes by their reciprocals
gives
\[
 yD_y=g[1/s,1/y]/s,\qquad
 yz F_{yz}=g[1/s,1/y,1/z]/s.
\]
In particular, $|g'(1/t)|=t^2|h(t)+t h'(t)|$ and
$g''(1/t)=t^3 f''(t)$. The script bounds these by $60$ and $1000$
respectively on $[8.5,25]$, and the exponential estimates cover the
rest. The mean value theorem gives the required estimates with the
factor $1/2$ for the second divided difference. This verifies the
first and last columns in \eqref{gs:mult}. The middle column follows
by taking geometric means. At coincident nodes the same bounds hold by continuity.

\subsection{Angular estimates}\label{gs:angle}
We first bound the sum that controls the terms involving $n_{jk}$.
\begin{equation}\label{gs:smallsum}
 \sum |n_{jk}B_jB_k|j^2 k^2<0.0045 .
\end{equation}
In fact, $9|B_3|<0.48$ and $j^2|B_j|\le1.4/j$ for $j\ge5$.
The term $j=k=3$ contributes at most $0.014(0.48)^2$.
The terms with exactly one index equal to $3$ contribute at most
$2(0.48)(0.0125)(1.4)(1-9/25)^{-1}(5^{-3}+1/50)$,
using positivity and the tail bound on $h$. The block $j,k\ge5$
contributes less than $0.00001$ by the derivative estimate for the diagonal
and, for $k>j$, the estimate
$|n_{jk}|\le80 j^8 e^{-1.59j^2}/k$.
Consequently $|L_{11}|\le 0.0045 t^2$.
The tests below give $|U|,|U''|,p/t\le1.28$, $p/t>0.8$, $D>1.6$,
so $|\alpha_j|\le 0.9j^2t$ and $|J|\le 0.006t^2$.

Put $\bar p=p/t$, $z=U''$, $a_0=2t^{-1}\int_0^t(c-U)$ and
$\bar G=G/t^2$, $\bar S=S/t^2$, $\bar C=C/t^2$, $\bar P=P/t^2$.
Evaluate the even series in $y=t^2$ via
\begin{align*}
 F_0&=-a_0/\bar p,&
 \bar S&=\frac{U}{\bar pD}\frac{-2(c-U)\bar p-za_0}{y},\\
 \bar G&=\frac{\int_0^t m}{t^4\bar p^2},&
 \bar C&=\bar G-\frac U D\left(-\frac{m}{t^3\bar p}-2z\bar G\right).
\end{align*}
The omitted $2L_{11}$ term in $m'$ contributes at most $0.003$ in $m/t^3$
and $0.00075$ in $t^{-4}\int_0^t m$. Use $m'=2pY'+2L_{11}$
and $Y=2B^0+l\kappa c_1-\sum_{j\in\J}(2/(j^2-1)+l)U_j c_j$.
Completing the square in $a$ in \eqref{gs:loss} leaves at least the form
with matrix $H$ in $(\eta,tv)$ plus $(\bar P-0.006)t^2|w|^2$, where
\begin{align*}
 H_{11}&=b-A^2/(4c)-0.006y,\quad
 H_{22}=\bar C-y\bar S^2/(4c)-0.006,\\
 H_{12}&=t(-\bar P/2+A\bar S/(4c)+0.006).
\end{align*}
On each closed cell the script verifies that $G\ge0$, that $H$ is
positive definite and that $\bar P-0.006>0$. Compactness and the completed square
give the asserted uniform coercivity in $a,\eta$.

Write $Q(d,e)=(d,e)H^{-1}(d,e)^\top$ and
$R_0=\max\{Q(t,-1),1/(\bar P-0.006)\}$. Thus
$|d\eta+etv|^2\le Q(d,e)\loss$ and $t^2|X|^2\le R_0\loss$.
To estimate the unweighted sums, use
\[
 W_0=\sum_{j\in\J} B_j c_j/j^2,\qquad
 W_0^0=B^0-\pi^2/8+t^2/2+\kappa\cos t ,
\]
where the latter is the part from $B^0$, obtained by integrating
the cosine expansion twice. Set $w_0=W_0'/t$.
Direct summation gives $\sum d_j=d\eta+etv$ and $\sum E_j=ftX$ with
\[
 d=\frac{-y\bar p w_0+UB}{D},\qquad
 e=\frac{Ut}{\bar pD}\frac{zw_0-\bar pB}{y},\qquad
 f=\frac{\bar p W_0+U w_0}{D}.
\]
Before division by $y$ the constant terms vanish identically by
$W_0''=-B$ and $z(0)=-\bar p(0)$.
The script bounds $\sqrt{Q(d,e)}$ by $0.110$ and
$|f|\sqrt{R_0}$ by $0.064$. For the weighted sums the tests give
\[
 \sum_{3\le j\le11}\frac{|B_j|}{j^3}
       \sup_t\sqrt{Q(\beta_j,\gamma_j/t)}<0.0169,\qquad
 \sum_{3\le j\le11}\frac{|B_j|}{j^4}
       \sup_t\frac{|\alpha_j|}{t}\sqrt{R_0}<0.0093 .
\]
The individual coordinate bounds are $\sqrt{Q(1,0)}<3.2$,
$\sqrt{Q(0,1)}<6.7$, $\sqrt{R_0}<5$.
For $j\ge13$ we have $|B_j|\le1.29/j^3$, $|\beta_j|\le j$
and $|\gamma_j|\le j^2t$. Indeed,
$\sqrt{U^2+p^2}\le\sum_j j|U_j|<1.28$ by the Fourier coefficients,
so the Cauchy--Schwarz inequality gives $|\beta_j|\le 1.28j/D$. To bound $|\gamma_j|$, write
$L_j=\sin(jt)/t$ and use
\[
 \gamma_j=\frac{U}{\bar pD}(-z L_j-j\bar p c_j),\qquad
 |L_j-jc_j|\le j^2t/2,\qquad |z+\bar p|\le t .
\]
The last bound follows by averaging $U''$ and using $|U'''|<2$
from the Fourier series. For $m>1$ convexity yields
$\sum_{j\ge13}j^{-m}\le 12^{1-m}/(2(m-1))$ over odd integers.
Consequently the two omitted tails in the weighted sums of
\eqref{gs:cost} are at most
\[
 1.29\left(\frac{3.2}{8\cdot12^4}+
           \frac{6.7}{6\cdot12^3}\right)=\frac{989}{1152000},
 \qquad
 \frac{1.29\cdot4.5}{8\cdot12^4}=\frac{43}{1228800}.
\]
Adding these bounds to $0.0169$ and $0.0093$, respectively, proves
the last two estimates of \eqref{gs:cost}.

\subsection{Implementation details for the angular tests}
The script \texttt{verify.py} divides $[0,\pi/2]$ into 2400 equal cells. It uses the
cosine series truncated at degree 50 for the fundamental
mode and the corrections at modes three and five. It retains all products of the resulting polynomials.
For the individual tests with $j=3,5,7,9,11$, the script computes
$\cos(jt)$ and $\sin(jt)/t$ by the angle addition formulas.
On the first $100$ cells it evaluates $\gamma_j/t$ using the Taylor
series of $-z-\bar p$ and $L_j-jc_j$, removing the constant terms
before dividing by $y$. On these cells $jt<0.73$.
No interval containing zero is used as a divisor.

To quantify the truncation error, we
bound the first omitted cosine term by $8^{52}/52!$ for $j\le5$ on this interval.
After up to two differentiations and removal of up to two powers of
$t^2$, bound each omitted monomial by evaluating it with
absolute coefficients at $\pi/2$ and sum geometrically. The omitted
$j\ge7$ profile coefficients satisfy
$|U_j|\le 11j^3e^{-1.59j^2}$. The corresponding corrections to $B^0$
are at most $j^2|U_j|$, and those to $W_0^0$ at most $|U_j|$.
To track errors through cancellation, set $Y_0=(\pi/2)^2$ and
$\|A\|_{Y_0}=\sum_{i\ge0}|a_i|Y_0^i$ for $A(y)=\sum_{i\ge0}a_i y^i$.
For $\mathcal S A=(A-A(0))/y$, continued at zero, we have
\[
 \|\mathcal S A\|_{Y_0}\le Y_0^{-1}\|A\|_{Y_0},\qquad
 \|AB\|_{Y_0}\le\|A\|_{Y_0}\|B\|_{Y_0}.
\]
The first estimate follows by shifting coefficients and the second
by the Cauchy product. The numerators for $\bar S$ and $e$ have
zero constant term. Applying $\mathcal S$ also to the error series
controls the first cell without dividing by an interval containing zero.

In this norm each of $U,c-U,\bar p,z,a_0,B,W_0,w_0,Y'/t$ is bounded by
$100$ by the hyperbolic cosine series and $|U_3|<0.000081$,
$|U_5|<4\cdot10^{-15}$. The preceding tails give errors below
$\delta_0=10^{-17}$ in these factors. In particular, the tail
of the differentiated cosine series is bounded by $(40/39)52^2 8^{52}/52!<3.15\cdot10^{-18}$.
Each pairwise product therefore has error at most
$(200+\delta_0)\delta_0<201\delta_0$. Integration of normalized
series only divides coefficients by positive integers. For example,
the numerator $-2(c-U)\bar p-za_0$ uses two products, and
$zw_0-\bar p B$ uses two more, with the constant term removed in each
numerator. The bound $6\cdot201\delta_0<10^{-13}$ covers each
expression, including the product $2\bar p\,Y'/t$ in $m'/t^2$.
The separate error from $L_{11}$ is included as in Appendix~\ref{gs:angle}.
For $\cos t$ and $\sin t/t$ alone the script uses $10^{-21}$.
All strict comparisons use integer endpoints and upward-rounded
square roots.

\subsection{Reproduction of the bounds}
In \texttt{verify.py}, \texttt{make} forms the angular polynomials,
\texttt{local} computes the matrix and its dual quadratic form,
and \texttt{scan} checks the norms on the angular cells.
The function \texttt{scalar} in \texttt{spectral.py} checks
\eqref{gs:mult} using the preceding tail estimates.
A second implementation, \texttt{recheck.py}, verifies these bounds
with binary midpoint-radius arithmetic. It uses the variables
$(\eta,t(\eta-v))$ for the quadratic form and covers
$0\le t^2\le2.468$ by 4096 intervals. It bounds the chord error for
each polynomial by its maximal absolute second derivative times
the squared cell length divided by eight. The derivative bound uses
the convex hull property of the Bernstein basis \cite{Farouki},
also used in Appendices~\ref{sec:finitegap} and~\ref{sec:explicitgap}.
The second implementation uses a single frequency expansion
for $P_0$ on $[0,25]$ and 20000 intervals. The primary frequency and angular tests use only \texttt{verify.py}
and \texttt{spectral.py}.

\section{Separation and comparisons through dimension thirteen}\label{sec:finitegap}
This appendix and Appendix~\ref{sec:explicitgap} use the notation
of Section~\ref{sec:geometry}. We begin with a constraint common to the
disk estimate and the next seven comparisons. Let
\(D_\sigma(y)=\av|\sigma(x+y)-\sigma(x)|^2\) on the torus.
If the signs at the two endpoints differ, at least one of the two steps changes the sign. Thus
\(D_\sigma(2y)\le2D_\sigma(y)\). Average over a Gaussian \(y\)
of covariance \(2tI\). By Parseval, for \(s_k=|2\pi k/L|^2\),
\[
 \sum_k|\widehat\sigma(k)|^2 H_t(s_k)\ge0,\qquad
 H_t(s)=1-2e^{-ts}+e^{-4ts}.
\]
\subsection{A uniform separation from dimension one}
For this comparison we return to the unscaled unit ball. Let
$m_d(t)=\av_{\mathbb B^d}e^{itx_1}\dd x$ and set
\[
 B_d(t)=tm_d'(t),\qquad
 L_d(t)=\frac{B_d(t)^2}{1-m_d(t)^2}\quad(t>0),\qquad L_d(0)=0 .
\]
Here $B_d(t)$ denotes a scalar function, distinct from the radius
derivative operator. The even moments of $x_1$, obtained by integrating
the density proportional to $(1-x^2)^{(d-1)/2}$ on $[-1,1]$, give
\begin{equation}\label{eq:series}
 m_d(t)=\sum_{j\ge0}z_j,\qquad z_0=1,\quad
 z_j=-\frac{t^2 z_{j-1}}{2j(d+2j)} .
\end{equation}

\begin{lemma}\label{lem:disk}
For every $t\ge0$,
\[
 L_2(t)+\tfrac3{100}H_{1/40}(t^2)\le\tfrac{999}{1000}.
\]
\end{lemma}
\begin{proof}
Write $x=t^2/4$. We first give rational certificates for the bounds
\begin{equation}\label{eq:diskbins}
 L_2(t)\le
 \begin{cases}
 24/25 & 0\le x\le5/4\ \text{or}\ 3\le x\le4,\\
 501/500 & 5/4\le x\le3 .
 \end{cases}
\end{equation}
Let $p_l(x)=\sum_{j=0}^l(-x)^j/(j!(j+1)!)$, $b_l=2xp_l'$.
By the alternating tails of \eqref{eq:series}, $m_2$ lies between
$p_9,p_{10}$, and $B_2$ between $b_9,b_{10}$. For each
$l,k\in\{9,10\}$ and each right side $R$ of \eqref{eq:diskbins},
it suffices to check nonnegativity of the polynomial
\[
 C(x)=\big[R(1-p_l(x)^2)-b_k(x)^2\big]/x .
\]
We check positivity on sixteen subintervals using the Bernstein basis.
Write $C(x)=\sum_{j=0}^{19} c_jx^j$, using zero padding.
For $i=0,\ldots,15$ use $R=501/500$ if $5\le i<12$ and
$R=24/25$ otherwise. The following sums satisfy
\[
 d_j=4^{-j}\sum_{r=j}^{19}\binom rj c_r(i/4)^{r-j},
 \qquad
 \min_{0\le a\le19}\sum_{j=0}^a
 d_j\frac{\binom aj}{\binom{19}j}>\frac1{4000}.
\]
The script \texttt{verify\_ball\_bounds.py} performs this check in rational arithmetic.
The sums being tested are the Bernstein coefficients of $C((i+u)/4)$
on $0\le u\le1$, by expanding each monomial in the Bernstein basis.
The Bernstein basis is nonnegative and sums to one, proving
\eqref{eq:diskbins} for $x>0$. At zero use $L_2(0)=0$.

For $t\ge4$ let $y=-\sqrt t\,B_2(t)/2$, $q=1-15/(4t^2)$.
Equation \eqref{eq:series} gives $m_2''+3m_2'/t+m_2=0$, hence
$y''+qy=0$ and $m_2=2t^{-3/2}(y'+3y/(2t))$.
Thus $E=y^2+(y')^2/q$ satisfies $E'=-q'(y')^2/q^2\le0$.
At $t=4$, the same alternating bounds give
$|m_2|<34/1000$, $|B_2|<73/100$, so
\[
 E(4)=B_2(4)^2+\frac4{q(4)}(2m_2(4)+3B_2(4)/16)^2<4/5 .
\]
Consequently $B_2^2\le4E/t\le4/5$ and
$m_2^2\le4t^{-3}(q+9/(4t^2))E\le1/20$ by Cauchy--Schwarz.
This suffices for $L_2\le24/25$ on the tail.

Finally $H_{1/40}(t^2)=1-2u+u^4$ for $u=e^{-x/10}$.
When $5/4\le x\le3$ we have $0.74\le u\le0.89$
by the alternating exponential series. Convexity and the two
endpoint values give $1-2u+u^4\le-0.12$. Elsewhere $H_{1/40}\le1$.
Combining these estimates with the bounds on $L_2$ proves the claim.
\end{proof}

\begin{proof}[Bounds in \eqref{eq:disk-gap}]
For $d\ge2$ condition on
the last $d-2$ coordinates of a uniformly distributed point in the unit ball. The first
two coordinates are then uniform on a disk of random radius $R\le1$, with $R=1$ for $d=2$.
Thus $m_d(t)=\mathbb E m_2(Rt)$ and $B_d(t)=\mathbb E B_2(Rt)$.
By the Cauchy--Schwarz and Jensen inequalities,
\[
 B_d(t)^2\le \mathbb E L_2(Rt)\,\mathbb E[1-m_2(Rt)^2]
 \le \mathbb E L_2(Rt)\,(1-m_d(t)^2).
\]
Use Lemma~\ref{lem:disk} inside the expectation.
For fixed $R$ the average of
$H_{R^2/40}(|\xi|^2)$ is nonnegative by the sign constraint above.
Summing over the Fourier masses and then taking the supremum gives
$a_d\le999/1000$. For $d=1$, $m_1(t)=\sin(t)/t$ gives
$L_1(\pi k)=1$ for every nonzero integer $k$. A mean-zero
sign of period two gives $a_1\ge1$.

For $2\le d\le5$, test with the sign of $\cos(tx_1)$, whose two
fundamental frequencies carry mass $8/\pi^2$. Take $t^2=9(d+2)/5$
in \eqref{eq:series}. Put $m_-=\sum_{j=0}^5z_j$,
$b_-=-\sum_{j=1}^6 2jz_j$. Both are positive, and the alternating
tails give $m_d\ge m_-$ and $-B_d\ge b_-$. Substituting the four
integers in this recurrence gives $m_->0.33$, $b_->0.86$ for
$d=2,3,4$ and $m_->0.36$, $b_->0.848$ for $d=5$.
Thus $a_d\ge 8b_-^2/(\pi^2(1-m_-^2))>2/3$ using $\pi<22/7$.
\end{proof}

We compare $a_{d-1}$ and $a_d$ for $3\le d\le13$ using finite
certificates. Each terminating decimal in a certificate denotes
an exact rational number. The reductions and error bounds
below suffice to check each comparison
without software for special functions.

\subsection{Tests and a translation constraint}
The sign of $\cos(tx_1)$ is periodic with period $2\pi/t$ and
has mass $8/\pi^2$ on the two fundamental modes. Hence
\begin{equation}\label{eq:coslower}
 a_j\ge (8/\pi^2)L_j(t).
\end{equation}
For $3\le d\le9$ the first coordinate of a uniform point on
the sphere in dimension $d$ has characteristic function $m_{d-2}$ by the slice formula. Averaging
$D_\sigma(2y)\le2D_\sigma(y)$ over $|y|=r$ shows that
\[
 H_{d,r}(t)=1-2m_{d-2}(rt)+m_{d-2}(2rt)
\]
has nonnegative mean when weighted by the
squared Fourier coefficients of any periodic sign, with $t$ the frequency length. Consequently, for any
finite list of nonnegative weights $w_i$,
\[
 a_d\le\sup_{t\ge0}\bigg(L_d(t)+\sum_i w_i H_{d,i/100}(t)\bigg).
\]
The constants for each dimension are given below.
\[
\begin{array}{c|rrrrrrr}
d & 3 & 4 & 5 & 6 & 7 & 8 & 9 \\ \hline
10^4 c_d & 7900 & 7300 & 6900 & 6660 & 6460 & 6330 & 6218 \\
100 t_d & 289 & 313 & 335 & 357 & 378 & 398 & 417
\end{array}
\]
Taking $(i,10^6w_i)$ from the list \texttt{weights} in
\texttt{small\_dimensions.py} gives
\begin{equation}\label{eq:smallcheck}
 L_d(t)+\sum_i w_i H_{d,i/100}(t)\le c_d
 <(8/\pi^2)L_{d-1}(t_d).
\end{equation}
We verify this estimate together with \eqref{eq:midcheck}
below. This proves $a_{d-1}>a_d$ for these seven pairs.
The comparison of $a_1$ and $a_2$ was proved in Lemma~\ref{lem:disk}
and its application.

\subsection{A differential inequality for periodic functions}
The next four comparisons require a different constraint. All
averages in the following lemma are normalized spatial averages.
\begin{lemma}\label{lem:cal}
Let $2\le d\le13$ and $T>0$. Every smooth real-valued function $u$
on $\T_T^d=\R^d/(T\Z^d)$ satisfies
\begin{equation}\label{eq:cal}
 (\av |u|)^2\le c_*\av\big[u^2+b_*(u+\Delta u)^2\big],
 \qquad c_*=\frac{102}{125},\quad b_*=\frac{23}{40}.
\end{equation}
\end{lemma}
\begin{proof}
We prove $\av[2|u|-u^2-b_*(u+\Delta u)^2]\le c_*$ and optimize
over scalar multiples of $u$. We add the divergence of
\begin{equation}\label{eq:vector}
 F\nabla u+G\big((\Delta u)I-\nabla^2u\big)\nabla u.
\end{equation}
Here $F$ is odd in $u$ and $G$ is even, so the vector field is unchanged
under $u\mapsto-u$. First consider points with $x=u>0$, $r=|\nabla u|>0$.
Write $R=(x^2+r^2)^{1/2}$, $y=x/R$, $\ell=1-y^2$,
$L=\max(1,R)$. Put
\[
 F=-x/2+f(y),\qquad G=g(y)/L,\qquad g(y)=\ell h(y).
\]
In ascending order the coefficients of $10^4 f$ and $10^4 h$ are
\[
\begin{aligned}
 &(0,12717,-9993,8336,-6892,4843,-2227,489),\\
 &(1696,-16,-2741,5124,-5327,3089,-764).
\end{aligned}
\]
We choose these coefficients to enforce the pointwise
bound below. The divergence term allows the
test to depend on the relative sizes of $u$ and $\nabla u$.

Choose coordinates with first axis along $\nabla u$. Let $H=\nabla^2u$,
$z=x+\Delta u$, $v=\sum_{i>1}H_{ii}$, and $w=(H_{i1})_{i>1}$.
Thus $H_{11}=z-x-v$. The two divergences in \eqref{eq:vector} are
\begin{align*}
 &r^2 F_x+F\Delta u+rF_r H_{11},\\
 &G((\Delta u)^2-|H|^2)+r^2G_x v+
              rG_r(H_{11}v-|w|^2).
\end{align*}
The mixed third derivatives cancel. Use
$|H|^2\ge H_{11}^2+2|w|^2+v^2/12$, by $d-1\le12$.
Set $k=0$ for $R<1$ and $k=1$ for $R>1$, and define
\begin{align*}
 E&=-R^2/2+R(2y+\ell f'-yf),&
 A&=f-Ry/2-y\ell f',\\
 q&=-yg'-kg,& C&=13h/12+q,\\
 P&=2h+q,& J&=Lyf'+R(g'-2yh).
\end{align*}
For instance, $rG_r=\ell q/L$ and
$r^2G_x-x(2G+rG_r)=R\ell(g'-2yh)/L$.
Provided $h\ge0$, the original integrand plus the divergence is at most
\[
 E+Az-b_*z^2+\frac{\ell}{L}
        \big(Jv+Pzv-Cv^2-P|w|^2\big).
\]
The following polynomial inequalities hold in the two regions:
\begin{align}
 &h>0,\qquad P>0,\qquad T=4b_*CL-\ell P^2>0,\notag\\
 &T(c_*-E)-CLA^2-\ell PAJ-b_*\ell J^2>0.\label{eq:calpoly}
\end{align}
Thus the form in $(z,v)$ is strictly concave for $\ell>0$.
Maximizing this form gives the upper bound
$E+(CLA^2+\ell PAJ+b_*\ell J^2)/T<c_*$.

Both tests in \eqref{eq:calpoly} reduce to the unit square.
In the inner region set $L=1,k=0$. In the outer region set $L=R,k=1$
and replace each polynomial $p(y,R)$ of $R$-degree $j$ by
$v^jp(y,1/v)$.
For a polynomial $\sum p_{ij}y^iv^j$ of bidegree $(m,n)$ use
Bernstein coefficients
\[
 \sum_{i\le a,\ j\le b}p_{ij}
       \frac{\binom ai\binom bj}{\binom mi\binom nj}
 \quad(0\le a\le m,\ 0\le b\le n).
\]
Stop subdividing a cell once all
its coefficients are positive. Otherwise bisect it, alternating the $y$ and $v$ directions starting with $y$.
Subdivision uses successive averages of neighboring coefficients
along that axis, retaining the two outer edges of the resulting triangle.
The numbers of terminal cells for $h,P,T$ and the last polynomial are
$(1,1,1,1)$ inside and $(1,1,1,37)$ outside. All operations use
rational arithmetic in \texttt{differential\_certificate.py}. Positivity follows
because the Bernstein basis is nonnegative and sums to one.

For completeness, the vector field in \eqref{eq:vector} is locally
Lipschitz even at $(u,\nabla u)=0$, where we set it equal to zero.
Indeed, the bounded angular factors, multiplied by $\nabla u$, give
degree-one homogeneous Lipschitz maps there. Away from the origin
the expressions are smooth across $r=0$ when $u\ne0$, as they depend
on $r^2$. At $R=1$ either one-sided formula gives the weak derivative
almost everywhere on that set since $\nabla R=0$ there almost everywhere.
On the zero set of $u$, both $\nabla u$ and the derivative of the
vanishing vector field are zero almost everywhere. At $r=0$, $u\ne0$,
the bound follows by continuity of the corresponding smooth formula.
The divergence therefore has integral zero on the torus.
\end{proof}

\subsection{Four intermediate comparisons}
By duality, \eqref{eq:cal} implies for every periodic sign $\sigma$
and any $t_0>0$,
\[
 \sum_{\xi}\frac{|\widehat\sigma(\xi)|^2}
 {1+b_*(|\xi|^2/t_0^2-1)^2}\le c_*.
\]
To see this, rescale the torus so that its frequencies become $\xi/t_0$,
pair the sign against real trigonometric polynomials and optimize
on finite symmetric frequency sets before passing to the limit.
For each dimension choose $t_0$, $A_d$ and $t_d$ as follows.
\[
\begin{array}{c|rrrr}
d & 10 & 11 & 12 & 13 \\ \hline
1000t_0 & 4524 & 4693 & 4857 & 5016 \\
1000A_d & 746 & 738 & 731 & 725 \\
1000t_d & 4348 & 4524 & 4693 & 4857
\end{array}
\]
We have
\begin{equation}\label{eq:midcheck}
 L_d(t)\big[1+b_*(t^2/t_0^2-1)^2\big]\le A_d,\qquad
 c_* A_d<(8/\pi^2)L_{d-1}(t_d).
\end{equation}
Thus $a_d\le c_*A_d<a_{d-1}$ by \eqref{eq:coslower}. In the
tightest comparison the upper bound for $a_{13}$ is $0.5916$,
whereas the test in dimension twelve gives more than $0.59167$.

\subsection{Verification of the scalar bounds}
The scripts \texttt{small\_dimensions.py} and \texttt{middle.py}
implement the finite checks for \eqref{eq:smallcheck} and \eqref{eq:midcheck}.
For the lower bound in dimension $d-1$,
\texttt{lower\_test} uses the first 31 terms of \eqref{eq:series}
for $m_{d-1}(t)$ and $tm_{d-1}'(t)$. For $0\le t\le5$ the sum
of the two absolute tails is bounded by
$\sum_{j>30}(1+2j)5^{2j}/(2j)!<10^{-36}$.
Use $\pi<355/113$ and enclose both series with the stated errors.
Subtracting $c_d$ for $3\le d\le9$ and $c_*A_d$ for $10\le d\le13$
from the respective lower tests gives more than $0.00007$ in each
case. Since $n=d-1\ge2$, this exceeds $0.00008/n^2$. For $n=1$
the disk estimate gives a gap of at least $0.001$.
The denominators $1-m_{d-1}(t_d)^2$ all exceed $1/2$.

For the upper bounds, subtract the left side from the proposed bound
and multiply by $1-m_d(t)^2$ for $t>0$. At zero use $L_d(0)=0$.
Put $x=(t/80)^2$. Expand the difference through degree 500 in $x$
using \eqref{eq:series}, divide by $x$ after dropping the zero
constant coefficient, and use Bernstein coefficients of degree 500 on
$[0,1]$, padding with zeros. Bisect intervals by the preceding
subdivision rule until each coefficient is greater than $10^{-6}$.
There are seven terminal intervals for $d=3,4$ and $10\le d\le13$,
eight for $5\le d\le8$, and ten for $d=9$.
Each terminal interval is tested separately in the Bernstein basis.
Both programs compare rational numbers before printing the six columns recorded in \texttt{run.log}. The first two give the dimension and the number of terminal intervals.
Column 3 gives the high-frequency upper bound rounded up.
The comparison threshold in column 4 is $c_d$ for $3\le d\le9$ and $A_d$ for
$10\le d\le13$. Column 5 gives $c_d$ or $c_*A_d$, respectively.
Column 6 gives the stripe lower bound rounded down.
The programs recheck both strict inequalities using the displayed decimals.

We next bound the truncation and rounding errors.
Each series argument has magnitude at most $80$.
A product of at most three series has a coefficient of degree
$j$ bounded in absolute value by $240^{2j}/(2j)!$, with an extra $(2j)^2$ for up to
two differentiated factors. The polynomial prefactors have degree
at most two and a sum of absolute coefficients below $10^6$.
Hence the discarded tail after division by $x$ is below $10^{-75}$
by a geometric bound starting at $j=499$.

In both programs each fixed-point operation truncates to a
multiple of $2^{-800}$. The series recurrence amplifies a single
rounding error by at most $e^{80}$ in coefficient sum, by comparing
successive factors with $80^2/((2j-1)2j)$ starting at $j=1$.
The error in a differentiated series is at most
$501000e^{80}2^{-800}$. Each exact factor has coefficient sum at most
$1001e^{80}$, so the total error after products and sums is below
$10^{-90}$. For a polynomial $\sum c_jx^j$ of degree at most $D$,
the Bernstein coefficients are
$\sum_{j\le i}\binom ij c_j/\binom Dj$. The divisions are performed
with $D$ additional binary places before binomial summation, costing
at most two final units of rounding error. Each subdivision level
adds at most $D$ more such units. These errors lie within the
margins of the finite checks.

For $t\ge80$ use the differential equation
$m_d''+(d+1)m_d'/t+m_d=0$, obtained from \eqref{eq:series}.
For $w=t^k m_j(t)$ we have
\[
 w''+(j+1-2k)w'/t+q w=0,\qquad q=1-k(j-k)/t^2.
\]
Where $q>0$, $q'\ge0$ and $j+1\ge2k$, the energy
$w^2+(w')^2/q$ is nonincreasing by differentiation.
Use $k=0$ for $m_d$ and for each sphere term at its own argument.
Since $B_d=-t^2m_{d+2}/(d+2)$, apply the rule also to $B_d$
and, in \eqref{eq:midcheck}, to $t^2 B_d$. For the latter use
$t^{-4}[1+b_*(t^2/t_0^2-1)^2]\le80^{-4}+b_*/t_0^4$.
At each left endpoint, the allowance for each of $m_d,B_d$ is
$\varepsilon=10^{-60}$. Indeed, the sum of the rounding and series
errors is at most
\[
 501000\,3^{80}2^{-800}+2\cdot1003\,80^{1002}/1002!<\varepsilon
\]
by the recurrence bound and the ratio test. The same allowance applies
to the sphere terms. In each linear combination we add the sum of
the absolute coefficients times $\varepsilon$ to the absolute value
of the computed combination, using $B_d'=-dB_d/t-tm_d$.
For an upper enclosure $w$ of the energy of $m_d$ the code uses
$10^{-15}(\lfloor 10^{15}\sqrt w\rfloor+2)$ as an upper bound for
its square root. All denominators are checked to be positive.
Every tail bound holds with a margin greater than $10^{-6}$.

\section{An explicit starting dimension for projection}\label{sec:explicitgap}
We prove the following uniform inequality
\begin{equation}\label{eq:bridge}
 \mathbb E Q_n(sZ)\ \ge\
 Q_{n+1}(s)+\frac{3Q_{n+1}(s)-1}{1000n^2}
 \qquad(s\ge0,\ n\ge13).
\end{equation}
Recall $Z=(1+1/n)(1-U)$ with $U\sim{\rm Beta}(1/2,n/2)$.
By the random hyperplane argument and \eqref{eq:pullback} this yields
\[
 a_n-a_{n+1}\ge(3a_{n+1}-1)/(1000n^2).
\]
In fact $a_j>0.36$ for $j\ge14$. In \eqref{eq:series} take
$t^2=j+2$. Alternating truncation gives
$m_j(t)\ge 1-1/2+(16/18)/8-1/48>0.58$ and
$-B_j(t)\ge1-1/2+(16^2/(18\cdot20))/8-1/48>0.56$.
By \eqref{eq:coslower} and $\pi^2<10$,
$a_j>(8/10)(0.56)^2/(1-(0.58)^2)>0.36$.
Thus \eqref{eq:bridge} gives a strictly positive gap of at least
$0.00008/n^2$ throughout this range.

\subsection{Reduction to a polynomial test}
First take $0<s\le28$, put $x=s/28$, $u=1/n$, and abbreviate
\[
\begin{aligned}
 m&=M_n(\sqrt{sZ}),& b&=B_n(\sqrt{(n+2)sZ}),\\
 M&=M_{n+1}(\sqrt{s}),& A&=B_{n+1}(\sqrt{(n+3)s}),\quad e=1-M^2.
\end{aligned}
\]
For $v=1-m^2$ we use the exact square remainder
\[
 b^2/v=2(A/e)b-(A/e)^2 v+(b-(A/e)v)^2/v.
\]
Here $0<v\le1$ almost surely for $s>0$. Replace the last denominator
by one to obtain a lower bound. Multiplying by $e^2$ and expanding gives
$e^2b^2+2Aebm^2+A^2(m^4-m^2)$. Take expectations and subtract the target
in \eqref{eq:bridge} multiplied by $e^2$. It suffices to show nonnegativity of
\begin{align}
 \mathcal P(u,x)&=u^{-2}\big[e^2\mathbb E b^2+
  2Ae\mathbb E(bm^2)+A^2(\mathbb E(m^4-m^2)-e)\big]\notag\\
 &\hspace{12mm}+(e^2-3A^2e)/1000 .\label{eq:certificate}
\end{align}
At $s=0$ inequality \eqref{eq:bridge} holds directly.

All subsequent products are truncated at degree $D=400$ in $x$.
For $d=0,1$ the series coefficients for the normalized multipliers
before projection are given by
\[
 p_0=1,\qquad p_j=-\frac{14}{j}\frac{1+(d+2)u}{1+(d+2j)u}p_{j-1}.
\]
The coefficients for the radius derivatives are $2jp_j$.
For $d=0$ multiply the degree $j$ coefficient of each product
inside an expectation by
\[
 Z_j=\mathbb E Z^j=\prod_{i=0}^{j-1}
 \frac{(1+u)(1+2iu)}{1+(2i+1)u}.
\]
These formulas also define real and complex parameter extensions.
The bracket in \eqref{eq:certificate} vanishes to order at least two
in $u$ coefficient by coefficient. Indeed, each factor of $Z_j$ equals
$1+2iu^2/(1+(2i+1)u)$, and the two ratios for $d=1,0$ differ by
$(2j-2)u^2/[(1+2ju)(1+(2j+1)u)]$. Replacing the projected series
by the target series and the moments by one makes the bracket zero.

For real $0\le u\le1/13$ the discarded tail of $\mathcal P/x^2$
is bounded by
\[
 10^4\sum_{j>400}(j+1)^4\,121^j/j!<10^{-18}.
\]
Here and below $x\in[0,1]$. To obtain the bound, expand the bracket
as products of at most eight series. Each ratio in $p_j$ is at most
one, and $Z_j\le(14/13)^j$. In a product of total degree $j$ the
two derivative factors contribute at most $4(j+1)^2$. Subtract the
zero bracket just described. Telescoping the ratios and the moment
factors introduces at most $2(j+1)^2 u^2(14/13)^j$ beyond the original
factorial majorants. The multinomial sum gives $112^j/j!$ before
the moment factor. This proves the bound, including the last term
of \eqref{eq:certificate}, by geometric summation.

\subsection{Checking the full parameter interval}
Divide the truncated polynomial by $x^2$ and use degree 400
Bernstein coefficients, padding with zeros. The constant and linear
terms before division vanish identically, since $e,A,b=O(x)$ and
$m^4-m^2=O(x)$ in the power series.
The script \texttt{projection\_certificate.py} performs the following tests.
\begin{enumerate}
\item For $14\le n<1024$ all coefficients exceed $1/2000$ before
rounding allowances. At $n=13$ the same holds after bisecting the
leftmost interval three times and keeping all four resulting intervals.
\item For $0\le u\le1/1024$ use $m_0=288$ nodes
$u_i=i/(1024m_0)$, $1\le i\le m_0$. For every Bernstein coefficient
let $v_i$ be its computed values. With $\Delta$ the forward difference,
the script checks
\[
 v_1-\sum_{j=1}^{m_0-1}\binom{m_0-1}{j}|\Delta^jv_1|>1/2000.
\]
This bounds the Newton interpolant below, since
$|\binom{z}{j}|\le\binom{m_0-1}{j}$ for $-1\le z\le m_0-1$,
$z=1024m_0u-1$. For $z<j-1$ the binomial coefficient has absolute value at most one, as
seen by bounding the factors on each side of zero separately.
\end{enumerate}

We control the interpolation error by bounding the coefficients on complex disks.
On every disk of radius $1/1000$ centered on $[0,1/1024]$ one has
$|u|\le0.002$ and $\operatorname{Re}u\ge-0.001$. For $j\le400$,
\[
 \prod_{i=1}^j\frac{1006}{999-2i}\le2^j,\qquad |Z_j|\le
 \exp\left(\sum_{i<400}\frac{2i(0.002)^2}{0.201}\right)<25 .
\]
The first inequality is verified using integer products in
\texttt{tails.py}. Thus the coefficient sums of each multiplier
and derivative are bounded by $e^{28}$ and $56e^{28}$ respectively.
In the bracket we allow a factor of $10^6$ for division by $u^2$.
For $|u|<0.001$ this follows from the maximum principle on the
disk centered at zero and the removability of the singularity proved above.
Expanding \eqref{eq:certificate} gives fewer than 40 signed products,
counting multiplicities. Each contains at most eight series factors,
at most two of them differentiated, and at most one application of
the moment multiplier $Z_j$. Thus each Bernstein coefficient is bounded by
\[
 40\cdot25\cdot56^2\cdot10^6 e^{8\cdot28}<e^{253}<e^{260},
\]
since removing the two initial zero coefficients preserves the
coefficient sum and the Bernstein conversion has entries of absolute
value at most one. The Lagrange interpolation error
is at most
\[
 e^{260}m_0!\left(\frac{1000}{1024m_0}\right)^{m_0}<10^{-12}
\]
by Cauchy's derivative estimate and
$\prod_i|1024m_0u-i|\le m_0!$.

We bound the fixed-point error separately. The binary precision
$B$ is 384 bits for the finite list and 880 bits for the nodes.
The script accumulates each polynomial product in integer
arithmetic and rounds down once per coefficient. Writing $\varepsilon=2^{-B}$, the multiplier
recurrence introduces an error of at most $401e^{14}\varepsilon$ in coefficient sum,
and the differentiated version at most $800$ times that. Each
factor has coefficient sum less than $4\cdot10^7$ and error at most
$10^{12}\varepsilon$. On the finite list, $(14/13)^{400}<10^{13}$
bounds the moments and $401\cdot10^{13}\varepsilon$ bounds the error
in their recurrence. At the interpolation nodes the corresponding
bounds are $2$ and $802\varepsilon$, since $(1+1/1024)^{400}<2$.

Division by $u^2$ amplifies the errors by at most
$1023^2=1\,046\,529<2\cdot10^6$ on the finite list and by at most
$(1024\cdot288)^2<10^{11}$ at the interpolation nodes. Thus
$2\cdot10^{19}$ bounds the product of the
two factors in either case. Expanding into fewer than 40 signed products
of at most eight factors bounds the error in coefficient sum by
\[
 40\cdot(2\cdot10^{19})(4\cdot10^7)^8
 \left(8\frac{10^{12}}{4\cdot10^7}+10^4\right)\varepsilon
 <10^{90}\varepsilon.
\]
The term $10^4$ covers the moment recurrence and at most 401 units of
coefficient-sum error per truncated multiplication. The bound
$10^{90}\varepsilon$ also covers Bernstein conversion and the three
subdivisions. Forward differences and interpolation amplify the node
errors by at most $3^{288}$. The script \texttt{tails.py} checks both amplification bounds,
the numerical coefficient above and the final inequalities
\[
 10^{90}2^{-384}<10^{-10},\qquad
 10^{90}3^{288}2^{-880}<10^{-10}.
\]
Together, the rounding, truncation and
interpolation errors are smaller than the margin $1/2000$. This completes the proof on
the compact frequency range.

\subsection{The tail for the finite list}
For $s\ge28$ and $13\le n<1024$ put $d=n+1$, $t^2=28(d+2)$.
At this starting point the test in \texttt{tails.py} gives
\[
 n^2\frac{B_d(t)^2+(dB_d(t)+t^2m_d(t))^2/(t^2-2d)}
            {1-m_d(t)^2-B_d(t)^2/t^2}<\frac{1}{2000},
 \qquad m_d(t)^2+B_d(t)^2/t^2<1/2.
\]
Denote the two expressions by $R$ and $z$, respectively.
Using 401 terms at $x=1$ and 360 binary places gives approximations
$\widehat R,\widehat z$. The script first bounds $\widehat z$ to
control the denominator. It then computes $\widehat R$ by exact
rational division and checks the bound for the quotient.
\[
 \widehat z+10^{-60}<4.4\cdot10^{-9}<1/2,\qquad
 \widehat R+10^{-60}<0.000416<1/2000.
\]
Indeed, the recurrence estimate and the tail
$\sum_{j>400}(1+2j)14^j/j!$ give errors below $10^{-94}$
in $m_d,B_d$. Since $t^2<30000$, the first test bounds the computed
absolute values of both by one. Thus $|z-\widehat z|<10^{-92}$,
so both denominators $1-z,1-\widehat z$ exceed $1/2$.
In the numerator, the combination $dB_d+t^2m_d$ has modulus below
$7\cdot10^4$ and error below $4\cdot10^{-90}$. Using
$t^2-2d>1$ and $n^2<2\cdot10^6$ gives
$|R-\widehat R|<10^{-60}$.

As an independent check that avoids this precision estimate,
\texttt{independent\_bounds.py} sums \eqref{eq:series} and its
radius derivative through $j=100$ in rational arithmetic. If $m,b$
are the partial sums and $r=|z_{101}|$, the errors are at most
$r$ and $202r$, since the successive absolute ratios in both tails
are at most $14/100$. Put $v=t^2$ and $z^+=(|m|+r)^2+(|b|+202r)^2/v$.
For each of the 1011 dimensions the script checks $z^+<4.4\cdot10^{-9}$
and
\[
 R\le\frac{n^2}{1-z^+}\left((|b|+202r)^2+
 \frac{(|db+vm|+(202d+v)r)^2}{v-2d}\right)<0.000416 .
\]
By monotonicity of the energies for $m_d$ and $B_d$ we obtain
$n^2Q_{n+1}(s)<1/2000$ on the whole tail, enough for
\eqref{eq:bridge} by nonnegativity.

\subsection{The tail for all larger dimensions}
Let $n\ge1024$. We first bound the weight and its derivative with respect to $\log s$.
\begin{equation}\label{eq:tailest}
 0\le Q_n(s)\le20\quad(s\ge0),\qquad
 |sQ_n'(s)|\le 0.00004,\quad Q_n(s)<0.00001\quad(s\ge20).
\end{equation}
For $s\le20$ apply the Cauchy--Schwarz inequality to the covariance of the normalized
coordinate and the exponential to get $Q_n(s)\le s$.
For the remaining estimates, put $t^2=(n+2)s$ and
\[
 f_j(t)=\frac{t^{2j}m_{n+2j}(t)}{\prod_{i=1}^j(n+2i)} .
\]
Then $tf_j'=2jf_j-f_{j+1}$ and the energy criterion for $w$ applies
with $q=1-2jn/t^2$ for $0\le j\le2$.
At $t_0=\sqrt{20(n+2)}$ and $j\le3$ we have
$0<m_{n+2j}(t_0)\le\exp[-t_0^2/(2(n+2j+2))]$.
Indeed, for $d=n+2j$, $t^{(d+1)/2}m_d(t)$ is positive and increasing
near zero and has second derivative
$((d^2-1)/(4t^2)-1)$ times itself. It therefore remains positive up to
$t_0$. Integrating the equation for $m_d$ in divergence form gives
$-m_d'(t)\ge t m_d(t)/(d+2)$ on that interval.
Thus $|f_j(t_0)|\le 20^j/20000$ for $0\le j\le3$.
The initial energies using $t_0>143$ and $q\ge0.8$ yield
\[
 |f_0|\le0.00006,\qquad |f_1|\le0.0011,\qquad |f_2|\le0.021
 \quad(t\ge t_0).
\]
Differentiating $Q_n=f_1^2/(1-f_0^2)$ and using
$s\partial_s=(t/2)\partial_t$ proves \eqref{eq:tailest}.

Write $c=\mathbb E Z^2=1+2/(n(n+3))$. The normalized ball
multipliers obey the exact identity
\[
 M_{n+1}(\sqrt s)=\mathbb E[Z M_n(\sqrt{sZ/c})].
\]
Indeed, $Z$-biasing the beta law for $Z/(1+1/n)$ increases its
first parameter from $n/2$ to $(n+2)/2$. In fact
\[
 \frac{\mathbb E Z^{j+1}}{c^j}=\prod_{i=0}^{j-1}
 \frac{(n+3)(n+2+2i)}{(n+2)(n+3+2i)},
\]
which gives the identity term by term in \eqref{eq:series}. Differentiation and
Cauchy--Schwarz with the probability weight $Z$ then give
$Q_{n+1}(s)\le\mathbb E[ZQ_n(sZ/c)]$, as for the disk comparison.
It follows that $Q_{n+1}(s)-\mathbb E Q_n(sZ)$ is bounded above by
\begin{align*}
 &\mathbb E[Z|Q_n(sZ/c)-Q_n(sZ)|]\\
 &\qquad+\mathbb E[|Z-1|\,|Q_n(sZ)-Q_n(s)|].
\end{align*}
On $Z\ge3/4$ and $s\ge28$ the relevant arguments exceed 20.
By \eqref{eq:tailest} the contribution is bounded by
$0.00004(\log c+(4/3)\mathbb E(Z-1)^2)<0.0002/n^2$.
The other part costs at most $100\mathbb P(U>1/4)<10^{-6}/n^2$:
the density of $U$ is proportional to $u^{-1/2}(1-u)^{n/2-1}$
with normalizing multiplier at most $\sqrt n$ by integrating over
$[0,1/n]$. Hence the probability is at most
$2\sqrt n(3/4)^{n/2-1}$. Since $Q_{n+1}(s)<0.00001$,
$0.0002+10^{-6}<(1-3Q_{n+1}(s))/1000$.
This proves \eqref{eq:bridge} on the full frequency range and completes the comparison.

\section*{Funding}
This research did not receive any specific grant from funding agencies
in the public, commercial, or not-for-profit sectors.

\section*{Declaration of competing interest}
There are no competing interests to declare.

\section*{Data and code availability}
The finite estimates in Appendices~\ref{gs:check}--\ref{sec:explicitgap}
require no empirical data. Supplement~S1 contains the Python scripts
and a reference log produced with Python~3.12.16. The scripts use
integer and rational arithmetic and require only the standard library.
From the extracted \texttt{certificates} directory, run
\texttt{python3 run\_all.py} with Python~3.10 or later and assertions enabled.

Supplement~S2 contains Lean~4.35.0 proofs corresponding to the ten
theorems, thirteen lemmas and four corollaries in this paper.
The analytic results verified in Lean include \eqref{eq:profiletail} for every $n\ge1$,
the one-sided limit following \eqref{gs:B0}, the critical-point formula
for \eqref{gs:loss} and the degree-one extension estimate in Section~6.3.
Lean also verifies the coefficient shift in Appendix~\ref{gs:check}
and the scalar exponential bound, amplification factors and error
margins in Appendix~\ref{sec:explicitgap}. In Appendix~C.3 the Python
scripts evaluate the bounds for the $1011$ integers $13\le n<1024$.
The Lean lemma transfers the stated approximation errors and numerical
margins to the exact inequalities. The file \texttt{Verification-Guide.pdf}
in S1 maps the finite estimates to the scripts. In S2,
\texttt{Index147.tsv} and \texttt{Statements147.txt} link the numbered
results to their Lean declarations.

\noindent\textit{Verification methods.}
The author used ChatGPT and Codex (OpenAI) to help write, debug and
test the Python scripts and to develop and check the Lean proofs.
Codex also helped compare the statements in the manuscript with
the Lean declarations listed in \texttt{Statements147.txt}.
The available records do not identify the exact model version for
every session. From the root directory of S2, run
\texttt{python3 verify\_all.py --from-source --jobs 2} to rebuild the
proofs, replay them in the Lean kernel, check the logs and run the
S1 tests. The verification runs without an AI service.

\section*{Declaration of generative AI and AI-assisted technologies in the manuscript preparation process}
The author used ChatGPT and Codex (OpenAI) to search and compare
the literature, explore proof strategies, draft and revise arguments,
and check intermediate estimates. This included revising the proof
in Section~\ref{sec:gauss} and examining the bounds on the nonlocal
remainder. The tools also assisted with manuscript organization,
English editing and \LaTeX{} preparation. Their role in the verification
code is described above. The author directed the revisions, requested
separate checks of the main arguments and takes responsibility for the
proofs, references, code and final manuscript.

\begingroup
\linespread{1.04}\selectfont
\setlength{\bibsep}{2.4pt plus 0.6pt}

\endgroup
\end{document}